\documentclass[11pt,a4paper]{amsart}
\usepackage{amsmath,amssymb,mathtools}
\usepackage[left=22mm,right=22mm,top=22mm,bottom=21mm]{geometry}
\usepackage{iftex}
\ifPDFTeX
  \usepackage[T1]{fontenc}
\fi
\usepackage{enumitem,needspace}
\usepackage[hidelinks,bookmarksnumbered=true]{hyperref}
\makeatletter
\@ifundefined{subjclassname@2020}{%
  \@namedef{subjclassname@2020}{2020 Mathematics Subject Classification}}{}
\makeatother

\newcommand{\R}{\mathbb R}
\newcommand{\Sph}{\mathbb S}
\newcommand{\HH}{\mathbf H}
\newcommand{\diver}{\operatorname{div}}
\newcommand{\dd}{\,d}
\newcommand{\sys}{\mathcal{L}}
\newcommand{\N}{\mathcal{N}}
\newcommand{\supp}{\operatorname{spt}}
\newcommand{\osc}{\operatorname{osc}}
\newcommand{\tr}{\operatorname{tr}}
\newcommand{\dist}{\operatorname{dist}}
\newcommand{\la}{\lambda}
\newcommand{\eps}{\varepsilon}

\theoremstyle{plain}
\newtheorem{master}{Theorem}
\newtheorem{theorem}{Theorem}[section]
\newtheorem{proposition}[theorem]{Proposition}
\newtheorem{lemma}[theorem]{Lemma}
\newtheorem{corollary}[theorem]{Corollary}
\theoremstyle{remark}

\numberwithin{equation}{section}

\newcommand{\startresult}{\Needspace{4\baselineskip}}
\setlist{itemsep=1pt,parsep=0pt,topsep=3pt}
\setlist[enumerate,1]{label=\textup{(\roman*)},leftmargin=*}
\allowdisplaybreaks[2]
\title[Entropy gaps and classification of translators]{Entropy gaps and classification\\of translating surfaces}
\author{Jiji Peng}
\hypersetup{pdftitle={Entropy gaps and classification of translating surfaces},pdfauthor={Jiji Peng}}
\address{School of Mathematics and Statistics, Wuhan University of Technology, Wuhan 430070, China}
\email{pengjiji@whut.edu.cn}
\date{}

\begin{document}

\begin{abstract}
Let $M$ be a complete, connected, embedded translating surface
without boundary in $\mathbb{R}^3$. We prove that if $M$ has finite
genus and entropy less than three, then it is a vertical plane, the
bowl soliton, a possibly tilted grim reaper cylinder or a $\Delta$-wing.
The pitchfork shows that the entropy bound for mean convexity is sharp.
If $M$ has finite entropy and $k\geq2$ ends, we show that its
entropy is at least $k+1$, regardless of its genus. Equality forces
the surface to lie in a vertical slab, with all but one of its ends
asymptotic to parallel vertical planes.
At entropy two, finite genus gives a single annular end. We use
the translator equation to separate its two sheets and follow their
Gaussian means over a range of scales. This gives a uniform bound
for the second moment in a fixed horizontal direction. The transverse
Gaussian measure in the original scale converges to two unit atoms
at the boundary values of the slab coordinate. Over a cone in the
limiting plane, the two graphs approach the boundary planes
exponentially, with all derivatives.
\end{abstract}

\maketitle
\setlength{\abovedisplayskip}{4.25pt plus 2pt minus 2pt}
\setlength{\belowdisplayskip}{4.25pt plus 2pt minus 2pt}
\setlength{\abovedisplayshortskip}{3.25pt plus 2pt minus 1pt}
\setlength{\belowdisplayshortskip}{3.25pt plus 2pt minus 1pt}

\section{Introduction}\label{sec:intro}

A translating surface moves with constant nonzero velocity under
mean curvature flow. After a rotation and a dilation, its position
vector $X$ and the associated flow satisfy
\[
  \HH=\Delta_M X=e_3^\perp,\qquad M_t=M+te_3 .
\]
Throughout the paper, $M^2\subset\R^3$ is smooth, complete, connected
and embedded, with no boundary. We write $g(M)$ for its genus.
The Gaussian entropy of a surface $N$ with area measure $\dd\mu_N$ is
\[
 \la(N)=\sup_{p\in\R^3,\,s>0}\int_N\rho_{p,s}\dd\mu_N,\qquad
 \rho_{p,s}(X)=\frac{1}{4\pi s}e^{-|X-p|^2/(4s)} .
\]
We use the abbreviation $\rho_s=\rho_{0,s}$. By a slab we mean the
region between two parallel vertical planes a finite distance apart.
We call $M$ mean convex if we can choose a unit normal so that $H\geq0$.

Hoffman, Ilmanen, Mart\'in and White~\cite{HIMW} classified complete
graphical translators. Chini~\cite{Chini} proved mean convexity
and classified complete simply connected translators of entropy
less than three in a slab. He conjectured that mean convexity
should hold without the slab assumption.

Gama, Mart\'in and M\o ller related the entropy of a translator
in a slab to its wings~\cite{GMM1}. For such surfaces of finite
genus, they proved uniqueness of the limiting configuration of
planes at finite entropy~\cite{GMM3} and obtained a classification
below entropy three~\cite{GMM2}. We remove the slab assumption.

\startresult
\begin{master}[Classification below entropy three]\label{thm:main}
Suppose that $g(M)<\infty$ and $\la(M)<3$. Then $M$ is congruent to one of
the following translating surfaces.
\begin{enumerate}
\item A vertical plane.
\item The bowl soliton.
\item A grim reaper cylinder, possibly tilted.
\item A $\Delta$-wing.
\end{enumerate}
In particular, $M$ is convex and diffeomorphic to $\R^2$. Moreover,
\[
 \min\{\la(M):g(M)<\infty,\ M\text{ is not mean convex}\}=3 .
\]
\end{master}

This proves Chini's conjecture for complete simply connected
translators and gives $\la(M)\ge3$ whenever $0<g(M)<\infty$.
The pitchfork of Hoffman, Mart\'in and White~\cite{Chini,HMW,Semigraphical}
attains the minimum.

Kunikawa~\cite{Kunikawa} showed that the number of ends of a complete
translator of dimension at least two is bounded by its entropy.
For embedded surfaces in $\R^3$ with several ends, we improve this
bound by one without a genus assumption.

To describe equality, represent each end $E$ by the closure of a
component outside a compact subsurface separating the ends. Define
\[
 \la_E=\lim_{s\to\infty}\int_{E-se_3}\rho_s\dd\mu .
\]
Lemma~\ref{lem:ends} gives finiteness of the number of ends and
existence of these limits at finite entropy. In the next theorem,
parallel planes are allowed to coincide.

\startresult
\begin{master}[Entropy and the number of ends]\label{thm:gap}
Suppose $\la(M)<\infty$ and $M$ has $k\geq2$ topological ends.
Then
\[
                        \la(M)\geq k+1.
\]
In the equality case, relabel the ends so that the following hold.
\begin{enumerate}
\item The masses satisfy $\la_{E_1}=\cdots=\la_{E_{k-1}}=1$
and $\la_{E_k}=2$.
\item Each of $E_1,\ldots,E_{k-1}$ is, outside a compact set, a
single graph over the complement of a disk in an affine vertical
plane. The graph function and its gradient tend to zero at infinity.
These planes are parallel.
\item The surface $M$ is contained in a slab.
\end{enumerate}
\end{master}

In particular, every translator of entropy less than three has just
one end. At entropy three, a surface with several ends would have two,
of masses one and two. Whether equality in Theorem~\ref{thm:gap}
can occur remains open.

Lynch and Tinaglia~\cite{LT} proved rigidity for proper translators
of finite topology with planar ends. Under a finite total curvature
assumption, Khan~\cite{Khan} obtained graphical asymptotics for
translating surfaces. Han~\cite{Han} proved that connected, properly
immersed translators with finite total curvature are affine planes in
dimensions at least two and arbitrary codimension.

In Section~\ref{sec:pre} we express the entropy as a sum of Gaussian
masses over the ends. Section~\ref{sec:ends} classifies the limits
of ends of mass less than two. An end of mass one approaches a
vertical plane so fast that its vertical flux across large circles
tends to zero. If all ends had mass one, the divergence theorem
would force the surface to be a plane. The resulting flux estimate
and the classification of limits give Theorem~\ref{thm:gap}.

Sun and Wang~\cite{SW} showed that every tangent flow at minus
infinity splits off the translation direction. In Section~\ref{sec:tangent}
we prove that a local bound on genus growth restricts the horizontal
factor to a line or a shrinking circle with integer multiplicity.
Below entropy three, this leaves a plane, a shrinking cylinder or
a double plane. The first two limits give the vertical plane and
the bowl soliton, respectively~\cite{Her}.

The double plane presents two difficulties. For finite genus, both
sheets belong to the same annular end, and even smooth convergence
after rescaling allows their distance to grow sublinearly in the
original scale. For convex ancient flows with positive mean curvature,
Bourni, Langford and Lynch~\cite{BLL} related smooth backward convergence
to a double plane to containment in a slab. M\o ller, Savas-Halilaj
and Smoczyk~\cite{MSS} also studied rigidity for ancient flows in
slabs. Here convexity is itself a conclusion.

In Section~\ref{sec:sheet} we use a quadratic barrier for the drift
Laplacian to control how vertical sections of the annular end can
turn back. This separates the sheets and gives smooth convergence.
In Section~\ref{sec:moment} we follow the Gaussian mean on each
sheet as the scale varies. If the least transverse second moment
were unbounded, the two normalized heights would have the same
limit, a solution of the heat equation in one space variable.
A small rotation would remove its linear part and contradict the
choice of minimizing direction and scale.

Section~\ref{sec:means} uses the moment bound to place the surface
in a slab. We identify the two atoms of the limiting transverse
measure and prove exponential convergence to the boundary planes
inside a cone. In Section~\ref{sec:finish} we recover the slab width
and complete the classification.

\Needspace{7\baselineskip}

\section{Gaussian estimates and the mass of ends}\label{sec:pre}

\subsection{Notation and basic identities}\label{subsec:notation}
From now on we assume $\la(M)<\infty$.

Write $A$ and $K$ for the second fundamental form and Gaussian
curvature. On $M$, for a local unit normal $\nu$ we use the trace
convention
\[
 H=\langle\nu,e_3\rangle,\qquad \HH=H\nu,\qquad
 \nu_i=\langle\nu,e_i\rangle\quad (i=1,2,3).
\]
The superscripts $\top$ and $\perp$ indicate tangent and normal
projection. We use $\nabla$ and $\Delta$ for the intrinsic gradient
and Laplacian, and $D$ for Euclidean differentiation. We identify
points with their position vectors and write $B_r(p)$ and $B_r^M(p)$
for the ambient and intrinsic balls, respectively.

Define the vertical and horizontal coordinates and the drift Laplacian by
\[
 z=\langle X,e_3\rangle,\qquad
 Y=X-ze_3,\qquad \sys=\Delta+\nabla z\cdot\nabla .
\]
For a horizontal unit vector $n$ we put $h_n(X)=\langle X,n\rangle$.
By the translator equation, $\nabla z=e_3^\top$ and
$\sys X=e_3^\perp+e_3^\top=e_3$. Using
$\sum_{i=1}^2|\nabla X_i|^2=1+\nu_3^2$, the chain rule yields
\begin{equation}\label{eq:identities}
 \begin{gathered}
 \Delta z=\nu_3^2,\qquad |\nabla z|^2=1-\nu_3^2,\qquad \Delta e^z=e^z,\\
 \sys z=1,\qquad \sys h_n=0,\qquad \sys |Y|^2=2(1+\nu_3^2).
 \end{gathered}
\end{equation}

Write $\dd\mu_N$ for the area measure of a surface or an integral
varifold $N$, including restrictions to Borel subsets. Write $\dd\mu$
if understood.
Its Gaussian area is $F_{p,s}(N)=\int_N\rho_{p,s}\dd\mu_N$.
Set $\la_M=\la(M)$, and retain $\la_E$ for the Gaussian mass of an
end defined in Section~\ref{sec:intro}. For $p\in\R^3$ and $s>0$ set
\[
 D_{p,s}=\HH+\frac{(X-p)^\perp}{2s},\qquad
 \mathcal D=D_{0,1}=\HH+\tfrac12 X^\perp ,
\]
where $\HH$ and $\perp$ refer to the surface under consideration.
For backward time $s>0$, the transverse Gaussian second moment is
\[
 I(s,n)=\int_{M_{-s}}h_n^2\rho_s\dd\mu .
\]
If $\sigma$ is a Radon measure, $(h_n)_\#\sigma$ is its pushforward
under $h_n$. We write $\delta_a$ for the Dirac measure at $a\in\R$.

For $R>0$, $S=R^2$ and rescaled backward time $\tau>0$, write
\[
 \Sigma_R=R^{-1}M,\qquad
 \N^S_\tau=\frac{M-S\tau e_3}{\sqrt S}
          =\Sigma_R-R\tau e_3 .
\]
The original backward time is $s=S\tau$, and $-\tau$ is the rescaled
forward time. In logarithmic time $u=\log s$, let $F$ denote either
$M$ or an end $E$ and set
\[
 V_u^F=e^{-u/2}(F-e^u e_3),\qquad V_u=V_u^M .
\]
In particular,
\[
 S^{-1/2}(F-S\tau e_3)=\sqrt\tau\,V^F_{\log(S\tau)},\qquad
 \N^S_\tau=\sqrt\tau\,V_{\log(S\tau)} .
\]

\subsection{Area estimates and preliminary geometry}\label{subsec:geometry}
Every translate and dilation $N$ of the surface satisfies the area bound
\begin{equation}\label{eq:area}
 \mu_N(B_r(p))\leq4\pi e^{1/4}\la(M)r^2 .
\end{equation}
Indeed, $\rho_{p,r^2}\ge e^{-1/4}/(4\pi r^2)$ on $B_r(p)$ and
$\la(N)=\la(M)$. For $m\ge0$, $s>0$ and $L\ge1$, set
$d=|X-p|/\sqrt s$. Then
\begin{equation}\label{eq:gausstail}
 \int_{N\cap\{d>L\}}(1+d)^m\rho_{p,s}\dd\mu_N
       \leq C_m\la(M)e^{-L^2/16}.
\end{equation}
This follows from $\rho_{p,s}=2e^{-d^2/8}\rho_{p,2s}$ and the
boundedness of $(1+d)^m e^{-d^2/16}$. Both bounds hold for Borel
restrictions by positivity and pass to
local weak limits of the area measures by approximation from below
with compactly supported nonnegative tests.

The area bound implies that $M$ is proper. For $p\in M$, put
\[
 \ell(X)=\dist_M(X,p),\qquad V(r)=\mu(B_r^M(p)),\qquad
 f(X)=|X-p|^2.
\]
On $B_r^M(p)$, $0<r<1$,
\[
 \Delta f=4+2\langle X-p,\HH\rangle\ge4-2r,\qquad
 |\nabla f|\le2r .
\]
Completeness gives compact support for
$\zeta_\eta=\min\{1,(r+\eta-\ell)_+/\eta\}$. As $|\nabla\ell|=1$
almost everywhere, coarea~\cite{EG} gives $V\in AC_{\rm loc}(0,1)$.
For $r+\eta<1$, integration by parts yields
\[
 (4-2r)V(r)\le\int_M\zeta_\eta\Delta f\dd\mu
 \le 2(r+\eta)\frac{V(r+\eta)-V(r)}{\eta}.
\]
Letting $\eta\downarrow0$ gives $2rV'(r)\ge(4-2r)V(r)$ almost
everywhere. Hence $e^rV(r)/r^2$ is nondecreasing with limit $\pi$
at zero. If $M$ were not proper, a sequence of points in a bounded
ambient ball would escape every compact intrinsic ball. By completeness
we could choose pairwise disjoint intrinsic balls
$B_r^M(p_i)\subset B_C(0)$ for some fixed $0<r<1$, whence
\[
 \mu(M\cap B_C(0))\ge\sum_i\pi r^2e^{-r}=\infty
\]
in contradiction to \eqref{eq:area}. If $M$ were compact, integrating
the identity $\Delta e^z=e^z$ in \eqref{eq:identities} would give
$0=\int_M e^z\dd\mu>0$.

If the normal line bundle were nontrivial, displace a loop
reversing the normal by a sufficiently small distance in a tubular
neighborhood of its compact image. The displaced path avoids $M$,
and its endpoints are opposite points on one normal segment.
Closing by that segment gives a loop $\gamma$ meeting $M$ once
and transversely. Extend
$\gamma$ to a disk map $\varphi$ transverse to $M$~\cite{Lee}. Properness
makes $\varphi^{-1}(M)$ a compact one-manifold with
$\#\partial\varphi^{-1}(M)=\#\gamma^{-1}(M)=1$, contrary to parity.
Thus $M$ is two-sided.

If $H\equiv0$, then $e_3\in TM$ and $A(e_3,\cdot)=0$ since
$De_3=0$. Together with $\tr A=0$ this gives $A=0$ in dimension
two. Completeness and connectedness give a vertical plane.

\subsection{Huisken's monotonicity formula and parabolic rescaling}
We take time derivatives along the normal velocity. In backward time,
Huisken's formula~\cite{H90} for a smooth test function $f$ with
compact spatial support reads
\begin{equation}\label{eq:huisken}
\begin{aligned}
 \frac{d}{ds}\int_{M_{-s}}f\rho_{p,s}\dd\mu
 &=\int_{M_{-s}}\bigl(-(\partial_t-\Delta)f
                  +f|D_{p,s}|^2\bigr)\rho_{p,s}\dd\mu .
\end{aligned}
\end{equation}
Indeed, $\partial_s\dd\mu=|\HH|^2\dd\mu$ and
\[
 (\partial_s-\Delta)\rho_{p,s}
       =\bigl(|D_{p,s}|^2-|\HH|^2\bigr)\rho_{p,s},
\]
so \eqref{eq:huisken} follows by integration by parts.

Suppose $f$, $\nabla f$ and $(\partial_t-\Delta)f$ have polynomial
growth locally uniformly in $s>0$. Let $\chi_L=\chi(X/L)$, with
$\chi\in C_c^\infty(B_2)$ equal to one on $B_1$. The product rule gives
\[
 \begin{aligned}
 &|(\partial_t-\Delta)(f\chi_L)-\chi_L(\partial_t-\Delta)f|\\
 &\qquad\le C\bigl(L^{-2}|f|+L^{-1}|\nabla f|\bigr)
          \mathbf 1_{B_{2L}\setminus B_L}.
 \end{aligned}
\]
By \eqref{eq:gausstail} and $|\HH|\le1$, the Gaussian integrals of
this error and of the discarded tails are $O(e^{-cL^2})$ on each
compact interval in $s>0$. Integrate \eqref{eq:huisken} there for
$f\chi_L$, let $L\to\infty$, then differentiate in $s$.

For an ambient function $f=f(X,s)$ we write $\partial_s^{\,a}f$
for its derivative at fixed $X$. The terms involving the normal
velocity cancel, since $\Delta f=\tr_{TM_{-s}}D^2 f+Df\cdot\HH$.
Thus, with $t=-s$,
\begin{equation}\label{eq:ambient}
  -(\partial_t-\Delta)f=\partial_s^{\,a}f+\tr_{TM_{-s}}D^2 f .
\end{equation}
In particular, $h_n$ solves the heat equation, and applying
\eqref{eq:huisken} to $h_n^2$ gives
\begin{equation}\label{eq:mono}
 I'(s,n)=\int_{M_{-s}}\bigl(2|\nabla h_n|^2+
                   h_n^2|D_{0,s}|^2\bigr)\rho_s\dd\mu\geq0 .
\end{equation}

For the local estimate, let $P_t$ be a portion of a translated,
parabolically rescaled flow of $M$. In
$B_{2d}(p)\times[t_0-s_0,t_0]$ assume that its space-time track is
relatively closed and that it is a smooth mean curvature flow
without spatial boundary. For
$\Theta(s)=\int_{P_{t_0-s}}\rho_{p,s}\dd\mu$ and $0<s\le s_0$ we have
\begin{equation}\label{eq:localdensity}
 \Theta(s)\le\Theta(s_0)+
 C\la(M)(1+s_0/d^2)e^{-d^2/(8s_0)} .
\end{equation}
Choose a smooth cutoff $0\le\chi\le1$, with $\chi=1$ on $B_d(p)$,
support in $B_{2d}(p)$ and $|D^2\chi|\le C/d^2$, and set
\[
 \Theta_\chi(s)=\int_{P_{t_0-s}}\chi\rho_{p,s}\dd\mu .
\]
Equations \eqref{eq:huisken} and \eqref{eq:ambient} give
\[
 \begin{aligned}
 0\le\Theta(s)-\Theta_\chi(s)&\le\int_{P_{t_0-s}\setminus B_d(p)}
            \rho_{p,s}\dd\mu\\
 &\le2\la(M)e^{-d^2/(8s)},\\
 \Theta_\chi'(s)&\ge -Cd^{-2}\int_{P_{t_0-s}\setminus B_d(p)}
                   \rho_{p,s}\dd\mu .
 \end{aligned}
\]
The exponential bound follows by comparing $\rho_{p,s}$ with $\rho_{p,2s}$.
Integrating the differential inequality from $s$ to $s_0$ and using
$\Theta_\chi(s_0)\le\Theta(s_0)$ proves \eqref{eq:localdensity}.

\subsection{Gaussian area estimates for the ends}

To estimate the error from cutting off an end, put
\[
 \omega(p)=|p|^{-1/2}e^{-(|p|+z(p))/2}\le |p|^{-1/2}
 \qquad(p\ne0).
\]

\startresult
\begin{lemma}[Gaussian mass of the ends]\label{lem:ends}
Let $E$ be the closure of an unbounded component outside a nonempty
smooth compact subsurface. Then the following hold.
\begin{enumerate}
\item $\sup_E z=\infty$ and
\[
 \lambda_E=\lim_{s\to\infty}F_{0,s}(E-se_3)\geq 1 .
\]
\item For all ambient centers $p$ of sufficiently large norm,
\begin{equation}\label{eq:endbound}
 \sup_{s>0} F_{p,s}(E-se_3)\leq\lambda_E+C_E\omega(p).
\end{equation}
\item There are finitely many topological ends. For disjoint representatives
$E_1,\ldots,E_k$ of all ends outside a compact set,
\[
                \la(M)=\sum_{i=1}^k\la_{E_i},\qquad 1\le k\leq\la(M).
\]
\end{enumerate}
\end{lemma}
\begin{proof}
Choose $0\le\chi\le1$ smooth on $\R^3$, zero near $\partial E$
and one outside $B_R$. Put $K_E=E\cap\overline B_R$ and extend
$\chi_t(X)=\chi(X-te_3)$ from $E+te_3$ by zero to $M_t$.
On the moving end, \eqref{eq:ambient} gives
\[
 \begin{gathered}
 (\partial_t-\Delta)\chi_t
 =-\bigl(\partial_3\chi+\tr_{TM_t}D^2\chi\bigr)(X-te_3),\\
 |(\partial_t-\Delta)\chi_t|\le C_E\mathbf 1_{K_E+te_3}.
 \end{gathered}
\]
For $G_p(s)=F_{p,s}(E-se_3)$ define
\[
 b_p(s)=\int_{E-se_3}\chi_{-s}\rho_{p,s}\dd\mu,\qquad
 a_p(s)=\int_{K_E}\rho_{p+se_3,s}\dd\mu .
\]
Then $0\le G_p(s)-b_p(s)\le a_p(s)$ and \eqref{eq:huisken} yields
\begin{equation}\label{eq:cutend}
 \begin{aligned}
 b_p'(s)&=\int_{E-se_3}\chi_{-s}|D_{p,s}|^2\rho_{p,s}\dd\mu
                  +\mathcal R_p(s),\\
 |\mathcal R_p(s)|&\leq C_E a_p(s).
 \end{aligned}
\end{equation}
For fixed $p$ and $s\ge2(|p|+R)$,
$a_p(s)\le\mu(K_E)(4\pi s)^{-1}e^{-s/16}$. Hence on $[1,\infty)$
\[
 \left(b_p(s)+C_E\int_1^s a_p(t)\dd t\right)'\ge0,\qquad
 0\le b_p(s)\le\la(M).
\]
The expression in parentheses has a finite limit. Thus $b_p$ and
$G_p$ have the same limit. Integrating
$|D_p\rho_{p,s}|\le Cs^{-1/2}\rho_{p,2s}$ along the segment from
$0$ to $p$ gives
\[
 |G_p(s)-G_0(s)|\le C\la(M)|p|s^{-1/2},
 \qquad \lim_{s\to\infty}G_p(s)=\la_E .
\]

For $|p|>2R+1$ and $X\in K_E$, put $d=|p-X|$ and $s=d\,e^v$. Then
\[
 \rho_{p+se_3,s}(X)
 =\frac{1}{4\pi d}
     \exp\left(-v-\frac{z(p)-z(X)}2-\frac d2\cosh v\right).
\]
Since $\cosh v\ge1+v^2/2$ and $d=|p|+O_E(1)$, we obtain
\[
 \begin{aligned}
 \int_0^\infty \rho_{p+se_3,s}(X)\dd s
 &\le C_E e^{-(|p|+z(p))/2}
        \int_{\R}e^{-dv^2/4}\dd v\le C_E\omega(p),\\
 \sup_{s>0}\rho_{p+se_3,s}(X)
 &\le C_E d^{-1}e^{-(|p|+z(p))/2}
        \sup_{v\in\R}e^{-v-dv^2/4}\le C_E\omega(p).
 \end{aligned}
\]
Here $\dd s=d\,e^v\dd v$ and the last supremum is $e^{1/d}$.
Integration over $K_E$ gives
\begin{equation}\label{eq:kernelerror}
 \int_0^\infty a_p(s)\dd s+\sup_{s>0}a_p(s)
          \leq C_E\omega(p).
\end{equation}
Integrating \eqref{eq:cutend} from $s$ to infinity yields
\[
 G_p(s)\le b_p(s)+a_p(s)
 \le\la_E+C_E\int_s^\infty a_p(t)\dd t+a_p(s),
\]
which proves \eqref{eq:endbound}. For $p\in E$ with $|p|>2R+1$,
smooth embeddedness gives
\[
 1=b_p(0+)=G_p(0+)\le\la_E+C_E\omega(p).
\]
Such $p$ have arbitrarily large norm by properness, so $\la_E\ge1$.
If $\sup_E z\le B$, comparison with $\rho_{2s}$ gives
\[
 G_0(s)\le 2\la(M)e^{-(s-B)^2/(8s)}\longrightarrow0\qquad(s>B),
\]
a contradiction. If $\la_E=1$, then $b_p(0+)=b_p(\infty)=1$
for $p\in E$ with $|p|>2R+1$. Integrating \eqref{eq:cutend} gives
\begin{equation}\label{eq:enddefect}
 \int_0^\infty\!\int_E\chi(X)|D_{p,s}(X-se_3)|^2
       \rho_{p+se_3,s}(X)\dd\mu(X)\dd s\leq C_E\omega(p)
\end{equation}
by \eqref{eq:kernelerror}.

Let $K_j=M\cap\overline B_{r_j}$, where $r_j\uparrow\infty$
are regular values of $|X|$ with $K_1\ne\varnothing$.
Write $\mathcal U_j$ for the unbounded components of $M\setminus K_j$.
Every complementary component meets a boundary circle in its closure,
so there are only finitely many. Properness and noncompactness imply
that at least one is unbounded. Disjointness and the mass bound give
\[
 1\le\#\mathcal U_j
 \le\sum_{U\in\mathcal U_j}\la_{\overline U}
 =\lim_{s\to\infty}\sum_{U\in\mathcal U_j}F_{0,s}(U-se_3)
 \le\la(M).
\]
The inclusions $M\setminus K_{j+1}\subset M\setminus K_j$ induce maps
\[
 \pi_j:\mathcal U_{j+1}\to\mathcal U_j,\qquad
 \pi_j(U')=U\quad\Longleftrightarrow\quad U'\subset U .
\]
If $\pi_j^{-1}(U)=\varnothing$, then $U$ lies in the union of
$K_{j+1}$ and finitely many relatively compact components of
$M\setminus K_{j+1}$, contradicting unboundedness. Thus
\[
 \#\mathcal U_j\le\#\mathcal U_{j+1}\le\lfloor\la(M)\rfloor .
\]
For some $j_0$ and all $j\ge j_0$, $\#\mathcal U_j=k$ and $\pi_j$
is bijective. Each $U\in\mathcal U_{j_0}$ therefore determines
exactly one nested sequence $(U_j)_{j\ge j_0}$, hence one end.
Two representatives of the same end agree outside a compact set,
since at any sufficiently large common stage they contain the same
unbounded component and only finitely many bounded components.

Let $E_1,\ldots,E_k$ represent the ends at such a stage. The remaining
compact part has Gaussian area $O(s^{-1})$ after translation by $-se_3$.
Consequently
\[
 L:=\lim_{s\to\infty} F_{0,s}(M-se_3)=\sum_{i=1}^k\la_{E_i}.
\]
For $p\in\R^3$, $s>0$ and $q=p-se_3$, monotonicity and the
center estimate above applied to $M$ give
\[
 F_{p,s}(M)=F_{q,s}(M-se_3)
 \le\lim_{T\to\infty}F_{q,T}(M-Te_3)=L\le\la(M).
\]
Taking the supremum over $p,s$ gives $L=\la(M)$.
\end{proof}

\subsection{Gaussian comparison and a half-space criterion}

Let $h=h_n-a$ for $a\in\R$ and put
$I_j(s)=\int_{M_{-s}}h^j\rho_s\dd\mu$ for $j=0,1,2$.
Equation \eqref{eq:mono} applies to $I_2$ with $h$ in place of $h_n$.
For any nonnegative convex $\Phi$ of at most polynomial growth,
$p\in M_{-t}$, $t\ge0$ and $s>0$, we have
\begin{equation}\label{eq:convex}
 \Phi(h(p))\le\int_{M_{-t-s}}\Phi(h)\rho_{p,s}\dd\mu .
\end{equation}
Indeed, in forward time $\theta$, smooth convex mollifications
$\Phi_\eta$ satisfy
\[
 -(\partial_\theta-\Delta)\Phi_\eta(h)
 =\Phi_\eta''(h)|\nabla h|^2\ge0.
\]
Apply \eqref{eq:huisken} about $(p,-t)$
using unit density at $p$, then let $\eta\downarrow0$ by
\eqref{eq:gausstail} and the common polynomial bound for $\eta<1$.

For $p\in M_{-s}$, take $\Phi=|\cdot|$ in \eqref{eq:convex} and
apply Cauchy--Schwarz to obtain
\[
 |h(p)|^2\le\left(\int_{M_{-2s}} |h|\rho_{p,s}\dd\mu\right)^2
 \le I_2(2s)\int_{M_{-2s}}\frac{\rho_{p,s}^2}{\rho_{2s}}\dd\mu.
\]
Completing the square, we find
\[
 \begin{aligned}
 \frac{\rho_{p,s}(X)^2}{\rho_{2s}(X)}
 &=\frac43 e^{|p|^2/(6s)}\rho_{4p/3,\,2s/3}(X),\\
 e^{|p|^2/(6s)}\rho_s(p)&=3\rho_{3s}(p).
 \end{aligned}
\]
The entropy bound now gives
\begin{equation}\label{eq:center}
 h(p)^2\rho_s(p)\le 4\la(M) I_2(2s)\rho_{3s}(p).
\end{equation}
In particular, \eqref{eq:gausstail} gives, for $L\ge2$,
\begin{equation}\label{eq:tail}
 \int_{M_{-s}\setminus B_{L\sqrt s}} h^2\rho_s\dd\mu
 \le C\la(M)^2 e^{-L^2/48} I_2(2s).
\end{equation}

\startresult
\begin{proposition}[From a half-space to a slab]\label{prop:half}
If $h\geq0$ on $M$ and $\la(M)<\infty$, then $\sup_M h<\infty$.
\end{proposition}
\begin{proof}
By \eqref{eq:huisken},
\[
 I_j'=\int_{M_{-s}}h^j|D_{0,s}|^2\rho_s\dd\mu\qquad(j=0,1).
\]
All three moments are nondecreasing. Cauchy--Schwarz
in space and time, followed by \eqref{eq:mono}, gives for $T>S$
\begin{equation}\label{eq:positive}
 \begin{aligned}
 0\le I_1(T)-I_1(S)
 &\le\sqrt{(I_0(T)-I_0(S))(I_2(T)-I_2(S))}\\
 &\le\sqrt{(\la(M)-I_0(S))I_2(T)} .
 \end{aligned}
\end{equation}
Suppose $I_2(s)\uparrow\infty$. By \eqref{eq:gausstail},
$I_2(s)\le C(1+s)$. Thus some $s_j\to\infty$ satisfy
$I_2(2s_j)\le4I_2(s_j)$, since otherwise
$I_2(2^ks)>4^k I_2(s)$ for every large $s$ and $k\ge1$.
Choose $L\ge2$ with $4C\la(M)^2e^{-L^2/48}\le1/2$ in
\eqref{eq:tail}. For $s=s_j$, \eqref{eq:center} gives
$0\le h\le C_L\sqrt{I_2(s)}$ on $M_{-s}\cap B_{L\sqrt s}$. Thus
\[
 \tfrac12 I_2(s)\le\int_{M_{-s}\cap B_{L\sqrt s}}h^2\rho_s\dd\mu
          \le C_L\sqrt{I_2(s)}\,I_1(s).
\]
Yet \eqref{eq:positive} gives, for every fixed $S$,
\[
 \limsup_{T\to\infty}\frac{I_1(T)}{\sqrt{I_2(T)}}
 \le\sqrt{\la(M)-I_0(S)}\longrightarrow0\quad(S\to\infty)
\]
by Lemma~\ref{lem:ends}, contradicting this lower bound.

For the pointwise bound the sign of $h$ is immaterial. Assume only
$\sup_{s\ge1}I_2(s)<\infty$.
Fix $p\in M$. On $B_{s^{3/4}}$ we have
$\rho_{p,s}/\rho_s\le e^{|p|/(2s^{1/4})}$. Outside this ball,
$|X-p|\ge s^{3/4}/2$ for large $s$. Applying \eqref{eq:convex}
to $h^2$ and \eqref{eq:gausstail} to $|h|\le|h(p)|+|X-p|$ yields
\[
 h(p)^2\le e^{|p|/(2s^{1/4})} I_2(s)
               +C_p(1+s)e^{-\sqrt s/64}.
\]
Letting $s\to\infty$ before taking the supremum in $p$ proves
\begin{equation}\label{eq:globalmoment}
             \sup_M h^2\le\lim_{s\to\infty} I_2(s).
\end{equation}
\end{proof}

\subsection{Rescaling the surface and its ends}

For $F=M$ or an end, $\partial_u X=-X/2-e^{u/2}e_3$ on $V_u^F$.
The normal velocity is $-\mathcal D$ since $\HH=e^{u/2}e_3^\perp$.
The first variation of Gaussian area gives
\begin{equation}\label{eq:rescaled}
 \frac{d}{du}\int_{V_u^F}\phi\rho_1\dd\mu
 =\int_{V_u^F}\bigl(\phi|\mathcal D|^2-
              D\phi\cdot\mathcal D\bigr)\rho_1\dd\mu
\end{equation}
for each $\phi\in C_c^1(\R^3)$ and all sufficiently large $u$.
The rescaled compact boundary of an end leaves every fixed
compact set. For $F=M$ we may take $\phi=1$ by cutoff approximation,
since $|\mathcal D|\le e^{u/2}+|X|/2$ and \eqref{eq:gausstail}
controls the errors on compact $u$-intervals. Integrating gives
\begin{equation}\label{eq:dissipation}
 \begin{gathered}
 \mathcal E(u)=\int_{V_u}|\mathcal D|^2\rho_1\dd\mu,\\
 \int_0^\infty\mathcal E(u)\dd u
 =\la(M)-\int_{V_0}\rho_1\dd\mu<\infty .
 \end{gathered}
\end{equation}

\startresult
\begin{lemma}[Simultaneous rescaling]\label{lem:rescale}
Let $S_j\to\infty$ and choose $u_j$ with $|u_j-\log S_j|\leq1$
and $\mathcal E(u_j)\to0$. After passage to a common subsequence
for $M$ and its finitely many ends, the following hold.
\begin{enumerate}
\item The sequence $V_{u_j}^F$ converges locally as an integral
varifold to a self-shrinker $V^F$ invariant under vertical translations.
\item The Gaussian mass satisfies $\int_{V^F}\rho_1\dd\mu=\la_F$.
\item We have
\[
 S_j^{-1/2}(F-S_j\tau e_3)\ \longrightarrow\ \sqrt\tau\,V^F .
\]
The convergence is weak convergence of area measures, uniformly on
compact subintervals of $\tau>0$.
\end{enumerate}
\end{lemma}
\begin{proof}
Fix $L>0$. The area bound \eqref{eq:area} and the positive lower
bound for $\rho_1$ on $B_L$ give
\[
 \int_{V_{u_j}^F\cap B_L}|\HH|^2\dd\mu
 \leq 2\int_{V_{u_j}\cap B_L}|\mathcal D|^2\dd\mu
            +\tfrac12 L^2\mu_{V_{u_j}}(B_L)\leq C_L .
\]
For large $j$ there is no boundary in $B_L$. Thus
\[
 \mu_{V_{u_j}^F}(B_L)+\|\delta V_{u_j}^F\|(B_L)
 \le \mu_{V_{u_j}^F}(B_L)+C_L^{1/2}\mu_{V_{u_j}^F}(B_L)^{1/2}\le C'_L.
\]
Since the varifolds are integral and there are finitely many ends,
Allard's compactness theorem~\cite{Allard} gives a common subsequence
with integral limits. For $Z\in C_c^1(\R^3;\R^3)$ we have
\[
 \int_{V_{u_j}^F}\left(\diver_{V_{u_j}^F}Z
               -\tfrac12\langle X^\perp,Z\rangle\right)\dd\mu
 =-\int_{V_{u_j}^F}\langle\mathcal D,Z\rangle\dd\mu\longrightarrow0 .
\]
Hence $\delta V^F(Z)=\tfrac12\int_{V^F}\langle X^\perp,Z\rangle\dd\mu$
and $\HH_{V^F}=-X^\perp/2$. By the translator equation,
\[
 \int_{V_{u_j}^F\cap B_L}|e_3^\perp|^2\dd\mu
 =e^{-u_j}\int_{V_{u_j}^F\cap B_L}|\HH|^2\dd\mu\to0 .
\]
Varifold convergence gives $e_3\in T_XV^F$ almost everywhere.
Testing the first variation with $\phi e_3$ gives
$\int_{V^F}\partial_3\phi\dd\mu=0$, hence vertical translation
invariance of $\mu_{V^F}$.

On a countably rectifiable carrier with its integer multiplicity,
$|\nabla_{V^F}z|=1$. Coarea~\cite{Federer} gives integer rectifiable
slice measures $\sigma_t$ for almost every $t$ and
\[
 \int_{V^F}\psi(Y)\eta(z)\dd\mu
 =\int_{\R}\eta(t)\!\int_{\R^2}\psi\dd\sigma_t\dd t
 \quad(\psi\in C_c(\R^2),\ \eta\in C_c(\R)).
\]
For each $\psi$, the measure $\sigma_t(\psi)\dd t$ is translation
invariant. Thus $\sigma_t(\psi)$ is constant almost everywhere.
A countable dense family of tests gives $\sigma_t=\mu_\Gamma$
almost everywhere for one integral varifold $\Gamma$. Rectifiability
then gives $V^F=\Gamma\times\R e_3$. By Lemma~\ref{lem:ends} and
\eqref{eq:gausstail},
\[
 \int_{V^F}\rho_1\dd\mu
 =\lim_{j\to\infty}F_{0,e^{u_j}}(F-e^{u_j}e_3)=\la_F .
\]

It remains to pass from the chosen times to a whole time interval.
Fix $B\geq1$ and write
\[
 U_j=[\log S_j-B,\log S_j+B],\qquad
 D_j=\int_{U_j}\mathcal E(u)\dd u\longrightarrow0
\]
by \eqref{eq:dissipation}. Integrating \eqref{eq:rescaled}
and applying Cauchy--Schwarz, we obtain
\[
 \osc_{u\in U_j}\int_{V_u^F}\phi\rho_1\dd\mu
 \leq \|\phi\|_\infty D_j+
       \|D\phi\|_\infty\sqrt{2B\la(M)D_j}\longrightarrow0 .
\]
Taking $\phi=\psi/\rho_1$ for $\psi\in C_c^1(\R^3)$ and then
approximating uniformly using \eqref{eq:area}, we get
\[
 \sup_{u\in U_j}\left|\int_{V_u^F}\psi\dd\mu
              -\int_{V^F}\psi\dd\mu\right|\to0
 \qquad(\psi\in C_c(\R^3)).
\]
By Section~\ref{subsec:notation}, for $\tau\in[e^{-B},e^B]$,
\[
 S_j^{-1/2}(F-S_j\tau e_3)=\sqrt\tau\,V^F_{\log(S_j\tau)} .
\]
The tests $\tau\psi(\sqrt\tau\,\cdot)$ form a compact family with
common compact support in the uniform norm. A finite $\eps$-net
and \eqref{eq:area} give the same limit uniformly in $\tau$.
\end{proof}

\startresult
\begin{lemma}[Smooth horizontal factors]\label{lem:curves}
Let $V^F$ be a limit in Lemma~\ref{lem:rescale}.
Suppose $V^F=\Gamma\times\R e_3$, where the support of $\Gamma$
is a smooth embedded curve without boundary, with locally constant
integer multiplicity. For some integer $m\geq1$,
one of the following holds.
\begin{enumerate}
\item $\Gamma$ is a line through the origin with multiplicity $m$
and mass $m$.
\item $\Gamma$ is the circle of radius $\sqrt2$ centered at the
origin with multiplicity $m$ and mass $m\sqrt{2\pi/e}$.
\end{enumerate}
\end{lemma}
\begin{proof}
Parametrize a component by arclength, with unit tangent $T$ and
unit normal $\eta$ chosen so that $T'=\kappa\eta$. The shrinker
equation and its derivative give
\[
 \begin{gathered}
 \kappa=-\tfrac12\langle Y,\eta\rangle,\qquad
 \kappa'=\tfrac12\kappa\langle Y,T\rangle,\\
 \kappa e^{-|Y|^2/4}=c .
 \end{gathered}
\]
Each component is closed in $\R^2$. For $c=0$ it fills a line
through the origin. Otherwise
$0<|c|\le\tfrac12 |Y|e^{-|Y|^2/4}$ forces compactness, so
Abresch and Langer~\cite{AL} give a circle. The equation fixes its
center and radius. Distinct curves on this list intersect, so there
is just one component. The normalized Gaussian lengths per sheet
are $1$ and $(4\pi)^{-1/2}2\pi\sqrt2\,e^{-1/2}=\sqrt{2\pi/e}$,
respectively, and the vertical factor has Gaussian mass one.
\end{proof}

\section{Entropy and the number of ends}\label{sec:ends}
For Theorem~\ref{thm:gap} choose disjoint end representatives
as in Lemma~\ref{lem:ends}.
For ends of mass less than two, a density bound excludes crossings
in the limit and the mod two boundary condition excludes triple junctions.

\subsection{Limits of individual ends}

\startresult
\begin{proposition}[Ends of Gaussian mass less than two]\label{prop:endmodels}
Suppose $\la(M)<\infty$. For any sequence $R_j\to\infty$ there is a
common subsequence along which the following hold.
\begin{enumerate}
\item For each end $E$ with $\la_E<2$,
\[
 N^E_{j,\tau}=R_j^{-1}(E-R_j^2\tau e_3)
 \longrightarrow N^E_\tau
\]
smoothly with multiplicity one on compact subsets of
$\R^3\times(0,\infty)$, with forward time $-\tau$.
\item The possible limits for each such $E$ are
\[
 \begin{aligned}
 N^E_\tau&=P_E, &&\la_E=1,\\
 N^E_\tau&=\Sph^1(\sqrt{2\tau})\times\R e_3,
     &&\la_E=\sqrt{2\pi/e},
 \end{aligned}
\]
where $P_E$ is a vertical plane through the origin and the circle is
centered at the origin in $(\R e_3)^\perp$.
\item All ends of mass less than two
have the same limit along this subsequence.
\end{enumerate}
\end{proposition}

\begin{proof}
Put $S_j=R_j^2$. By \eqref{eq:dissipation} we can choose
$u_j\in[\log S_j,\log S_j+1]$ with
\[
 \mathcal E(u_j)\le
 \int_{\log S_j}^{\log S_j+1}\mathcal E(u)\dd u\longrightarrow0 .
\]
Take the common subsequence in Lemma~\ref{lem:rescale}. Fix an end
with $\la_E<2$ and write $V_j=V_{u_j}^E$, $V=V^E$.

For $q\in\R^3$ and $0<r<1$, let $p_j=e^{u_j/2}q+(1-r)e^{u_j}e_3$.
Since $|p_j|\to\infty$, \eqref{eq:endbound} gives
\[
 \int_{V_j}\rho_{q,r}\dd\mu
 =F_{p_j,r e^{u_j}}(E-r e^{u_j}e_3)
 \le\la_E+C_E\omega(p_j).
\]
First let $j\to\infty$ at fixed $r$ using \eqref{eq:gausstail}.
Then $\int_V\rho_{q,r}\dd\mu\le\la_E$.
Set $\Theta_q(t)=\mu_V(B_t(q))/(\pi t^2)$. Since
$\delta V=-\HH_V\mu_V$ and $|\HH_V|\le |X|/2$, Allard's monotonicity
formula~\cite{Allard} makes $e^{(|q|+L)t/2}\Theta_q(t)$ nondecreasing
for $0<t<L$. Thus $\Theta_q(0+)=\Theta^2(\mu_V,q)$, which is at least
one on $\supp V$ by upper semicontinuity and integrality.
Radial integration gives
\[
 \int_V\rho_{q,r}\dd\mu
 =\int_0^\infty 2u^3e^{-u^2}\Theta_q(2\sqrt r\,u)\dd u
 \xrightarrow{r\downarrow0}\Theta^2(\mu_V,q).
\]
Indeed, $\Theta_q$ is bounded by \eqref{eq:area} and
$\int_0^\infty 2u^3e^{-u^2}\dd u=1$. Thus
\[
 1\le\Theta^2(\mu_V,q)\le\la_E<2\qquad(q\in\supp V).
\]

Write $[U]$ for the flat chain modulo two associated with an
integral varifold $U$. On each $B_L$, for all large $j$,
\[
 \begin{gathered}
 \partial[V_j]=0\ \text{in }B_L,\\
 \|\delta V_j\|(B_L)
 \le \mu_{V_j}(B_L)^{1/2}\|\HH_{V_j}\|_{L^2(B_L,\mu_{V_j})}
 \le C_L
 \end{gathered}
\]
by Lemma~\ref{lem:rescale}. White's closure theorem~\cite{WhiteMod}
therefore gives $\partial[V]=0$.

Fix $q\in\supp V$ and put $V^\sigma=(V-q)/\sigma$. For $0<\sigma<1$,
\[
 \mu_{V^\sigma}(B_L)\le C L^2,\qquad
 \|\HH_{V^\sigma}\|_{L^\infty(B_L)}
 \le\tfrac{\sigma}{2}(|q|+\sigma L).
\]
By Allard's compactness theorem~\cite{Allard}, along a subsequence
$\sigma_i\downarrow0$ the varifolds $V^{\sigma_i}$ converge to an
integral stationary varifold $C_q$. At almost every $t>0$,
\[
 \frac{\mu_{C_q}(B_t)}{\pi t^2}
 =\lim_{i\to\infty}\Theta_q(\sigma_i t)=\Theta^2(\mu_V,q).
\]
Equality in stationary monotonicity~\cite{Allard} makes $C_q$ a cone. Since
$\partial[V^{\sigma_i}]=0$, the same closure theorem yields
$\partial[C_q]=0$. Vertical invariance and tangency of $e_3$
pass to the limit. Slicing as in Lemma~\ref{lem:rescale} gives
$C_q=W\times\R e_3$, where $W$ is an integral one-dimensional cone.
For a horizontal test field $Z$ and $\eta\in C_c^1(\R)$ with
$\int\eta=1$ we have $\delta W(Z)=\delta C_q(\eta(z)Z)=0$.

Equality in stationary monotonicity makes the radial direction
tangent to $W$ almost everywhere. Thus radial coarea~\cite{Federer}
has Jacobian one away from the origin. For almost every $t>0$ let
$\eta_t$ be the counting measure of the slice at radius $t$, with
multiplicity, projected to $\Sph^1$. For a Borel arc $J\subset\Sph^1$
write $S_J=\{r\xi:r>0,\ \xi\in J\}$. Homogeneity gives
\[
 \int_0^r\eta_t(J)\dd t=\mu_W(B_r\cap S_J)
                       =r\,\mu_W(B_1\cap S_J).
\]
Differentiate in $r$ for all half-open angular intervals with
endpoints in $(\mathbb Q\cap[0,2\pi))\cup\{2\pi\}$. This countable
family determines finite measures. Thus, for fixed directions
$\xi_i$ listed with multiplicity,
\[
 \begin{aligned}
 \eta_t&=\sum_{i=1}^m\delta_{\xi_i}\quad\text{for a.e. }t>0,\\
 \mu_W&=\sum_{i=1}^m\mathcal H^1\!\lfloor(\R_+\xi_i).
 \end{aligned}
\]
Each half-plane $(\R_+\xi_i)\times\R e_3$ has boundary $\R e_3$, so
\[
 \partial[C_q]=0\ \Longrightarrow\ m\equiv0\pmod2,\qquad
 \tfrac m2=\Theta^2(\mu_V,q)\in[1,2).
\]
Hence $m=2$. For every $Z\in C_c^1(\R^2;\R^2)$,
$0=\delta W(Z)=-\langle Z(0),\xi_1+\xi_2\rangle$.
Thus $\xi_2=-\xi_1$ and $C_q$ is a plane $P$ of multiplicity one.

Along the chosen sequence, varifold convergence gives
\[
 \frac{\mu_{V^{\sigma_i}}(B_1)}{\pi}\to1,\qquad
 \int_{B_1}\|\pi_{T_X V^{\sigma_i}}-\pi_P\|^2
            \dd\mu_{V^{\sigma_i}}(X)\to0 ,
\]
where $\pi_T$ denotes orthogonal projection onto $T$.
The integral varifolds have density at least one on their supports and
$0\in\supp V^{\sigma_i}$. Their mass ratios, tilt excess and vanishing
$L^\infty$ mean curvature satisfy Allard's regularity hypotheses
\cite{Allard}. Thus $V$ is a multiplicity-one $C^{1,\alpha}$ graph
near $q$. The shrinker equation and elliptic regularity
\cite{GT} give smoothness. The horizontal section is therefore a smooth
embedded curve without boundary. Lemma~\ref{lem:curves} identifies
the model $N^E_\tau=\sqrt\tau\,V$.

Fix compact space-time cylinders $Q\subset\operatorname{int}Q'$,
$Q'\subset\R^3\times(0,\infty)$ in the variables $(q,\tau)$. Set
\[
 \Theta_j(q,\tau;s)=F_{q,s}(N^E_{j,\tau+s}),\qquad
 \Theta_\infty(q,\tau;s)=F_{q,s}(N^E_{\tau+s}).
\]
For fixed $s>0$, the kernels with centers in $Q'$ form a compact
family on every ball. Lemma~\ref{lem:rescale} and \eqref{eq:gausstail}
give
\[
 \lim_{j\to\infty}\sup_{(q,\tau)\in Q'}
 |\Theta_j(q,\tau;s)-\Theta_\infty(q,\tau;s)|=0.
\]
We claim that $\limsup_{s\downarrow0}\sup_{Q'}\Theta_\infty(q,\tau;s)\le1$.
For $s_i\downarrow0$ and $(q_i,\tau_i)\in Q'$ put
\[
 \widetilde N_i=s_i^{-1/2}(N^E_{\tau_i+s_i}-q_i),\qquad
 d_i=\dist(0,\widetilde N_i).
\]
Pass to a subsequence on which $d_i\to d\in[0,\infty]$. If
$d=\infty$, \eqref{eq:gausstail} gives $F_{0,1}(\widetilde N_i)\to0$.
If $d<\infty$, the $\widetilde N_i$ are planes or cylinders of radii
$\sqrt{2(\tau_i+s_i)/s_i}\to\infty$. After choosing convergent nearest
points and normals, the slices converge locally smoothly with
multiplicity one to an affine plane $P$ at distance $d$. Hence
\[
 \Theta_\infty(q_i,\tau_i;s_i)=F_{0,1}(\widetilde N_i)\to F_{0,1}(P)=e^{-d^2/4}\le1.
\]
This proves the claim.

The closed end is proper. For $0\le s\le1$ and $(q,\tau)\in Q'$,
\[
 \dist(q,\partial N^E_{j,\tau+s})
 \ge R_j\min_{Q'}\tau-\max_{Q'}|q|-R_j^{-1}\max_{\partial E}|X|
 \longrightarrow\infty .
\]
Thus \eqref{eq:localdensity} applies with $d=1$ and gives
\[
 \Theta_j(q,\tau;s)\le \Theta_j(q,\tau;s_0)+C\la(M)e^{-1/(8s_0)}
 \qquad(0<s\le s_0\le1).
\]
Let $\eps_W$ be White's regularity constant~\cite{White}. First
choose $s_0$ so that $\sup_{Q'}\Theta_\infty(q,\tau;s_0)\le1+\eps_W/3$ and
the error is at most $\eps_W/3$. Then choose $j$ large enough that
$\sup_{Q'}|\Theta_j-\Theta_\infty|$ at $s_0$ is at most $\eps_W/3$. It follows that
\[
 \sup_{(q,\tau)\in Q'}\ \sup_{0<r\le\sqrt{s_0}}
 \Theta_j(q,\tau;r^2)\le1+\eps_W .
\]
Cover $Q$ by finitely many open parabolic cylinders of diameter
less than $\sqrt{s_0}$ with closures in $\operatorname{int}Q'$.
The restricted flows are smooth, proper and without spatial boundary
there. Restriction only decreases the ratios. White's theorem
\cite{White} gives interior parabolic $C^{2,\alpha}$ graphical
estimates. The local graph $v$ in forward time $t=-\tau$ satisfies
\[
 v_t=a^{ij}(Dv)v_{ij},\qquad
 a(p)=\mathrm{Id}-\frac{p\otimes p}{1+|p|^2}.
\]
On smaller fixed cylinders, $(1+\|Dv\|_\infty^2)^{-1}\mathrm{Id}\le a\le\mathrm{Id}$,
and $a(Dv)$ has bounded parabolic $C^\alpha$ norm. For a linear equation
$w_t-a^{ij}w_{ij}-b^iw_i=f$ with uniformly elliptic $a$ and bounded
parabolic $C^\alpha$ coefficients, the interior Schauder estimate~\cite{Lieberman} gives
\[
 \|w\|_{C^{2+\alpha,1+\alpha/2}(Q_1)}
 \le C\bigl(\|w\|_{C^0(Q_2)}+\|f\|_{C^{\alpha,\alpha/2}(Q_2)}\bigr)
 \quad(Q_1\Subset Q_2).
\]
For $w=D^\beta v$, $|\beta|\ge1$, spatial differentiation gives
\[
 w_t-a^{ij}w_{ij}-\frac{\partial a^{ij}}{\partial p_\ell}(Dv)v_{ij}w_\ell
 =F_\beta,
\]
where $F_\beta=0$ for $|\beta|=1$ and otherwise contains spatial
derivatives of $v$ of order at most $|\beta|+1$. Applying the estimate
on successively smaller cylinders gives all spatial derivative bounds
by induction. Time derivatives follow from the equation. Points
converging outside $N^E_\tau$ would give a graph of positive area in a
fixed ball disjoint from $N^E_\tau$. Additional sheets near $N^E_\tau$
would give a second graph over a fixed disk. Both contradict the
multiplicity-one measure limit, so convergence on $Q$ is smooth
with multiplicity one.

At $\tau=1$ two distinct model supports intersect transversely.
Such intersections persist under local $C^1$ convergence by the
implicit function theorem, contradicting
$N^E_{j,1}\cap N^{E'}_{j,1}=\varnothing$ for distinct ends.
\end{proof}

\subsection{Planar ends in the original scale}

\startresult
\begin{theorem}[Ends of Gaussian mass one]\label{thm:unitend}
Suppose $\la_E=1$. Then the following hold.
\begin{enumerate}
\item There is a unique affine vertical plane
$P=\{h_n=a\}$ such that $\dist(p,P)\to0$ as $p\in E$ tends to infinity.
Here $n$ is a horizontal unit vector.
\item For $h=h_n-a$ and $r=|p|$
sufficiently large we have
\begin{equation}\label{eq:unitdecay}
 \begin{aligned}
 |h(p)|&\le C r^{-1/2}e^{-(r+z(p))/2},\\
 |\nabla h(p)|+|H(p)|&\le C r^{-1/2}e^{-(r+z(p))/4},\\
 |A(p)|&\le C r^{-1/2}.
 \end{aligned}
\end{equation}
\item Outside a compact set, $E$ is a single graph over the complement
of a disk in $P$, with graph function and first derivatives tending
uniformly to zero at infinity.
\end{enumerate}
\end{theorem}

\begin{proof}
Fix $p\in E$ with $r=|p|$ large and put $b=\sqrt r/4$. In the cylinder
$B_{2b}(p)\times(-4b^2,4b^2)$ the flow $E_t=E+te_3$ is proper and has no
boundary, since $|q-te_3|\ge r/2$ for every point $(q,t)$ there. For all
$s>0$, \eqref{eq:endbound} gives
\[
 \int_{E_{t-s}}\rho_{q,s}\dd\mu
 =\int_{E-se_3}\rho_{q-te_3,s}\dd\mu
 \le 1+C r^{-1/2}.
\]
White's local regularity theorem \cite{White} gives $|A(p)|\le C/b$.

For $X\in E$ we have
\[
 D_{p,s}(X-se_3)
 =\frac{\langle X-p,\nu(X)\rangle+sH(X)}{2s}\nu(X).
\]
Suppose $m=|H(p)|>0$. The intrinsic ball $B^M_{m/8}(p)$ lies in
$E\cap\{\chi=1\}$. On this ball we have $|\nabla H|\le |A|\le1$ for large
$r$, and hence $|H|\ge7m/8$. It follows that for $1\le s\le2$,
\[
 |D_{p,s}(X-se_3)|\ge 3m/8,\qquad
 \rho_{p+se_3,s}(X)\ge c>0.
\]
The intrinsic area bound $\mu(B^M_{m/8}(p))\ge c m^2$ and
\eqref{eq:enddefect} on this ball for $1\le s\le2$ give
\begin{equation}\label{eq:unitH}
 |H(p)|^4\le C\omega(p).
\end{equation}

Choose $t_0$ above $\partial E$ so large that $|\nabla z|\ge1/2$
on $E\cap\{z\ge t_0\}$, which is nonempty since $\sup_E z=\infty$.
By completeness and bounded speed, integral curves $\gamma$ of
$\nabla z/|\nabla z|^2$ there extend to all greater heights
$t=z(\gamma(t))$. Differentiating $Y=X-ze_3$ along these curves and applying
\eqref{eq:unitH} gives
\[
 \frac{d}{dt}Y(\gamma(t))
 =-\frac{H(\nu-He_3)}{1-H^2},\qquad
 \left|\frac{d}{dt}Y(\gamma(t))\right|
 \le Ce^{-t/4}.
\]
Thus each curve has a horizontal limit $b_\gamma$ with
\begin{equation}\label{eq:unittrajectory}
 |Y(\gamma(t))-b_\gamma|\le Ce^{-t/4},
\end{equation}
where $C$ is independent of the curve.

By Proposition~\ref{prop:endmodels}, along some sequence $R_j\to\infty$
the surfaces $R_j^{-1}(E-R_j^2e_3)$ converge smoothly with multiplicity
one to a vertical plane $n^\perp$. For any two fixed curves $\gamma$
and $\gamma_0$, their rescaled points at height $R_j^2$ approach
the origin and lie on a single graph of slope at most $\delta_j\to0$
over a fixed disk. Hence
\[
 \begin{gathered}
 |\langle v_j,n\rangle|\le\delta_j|v_j|,\\
 v_j=Y(\gamma(R_j^2))-Y(\gamma_0(R_j^2))\to b_\gamma-b_{\gamma_0}.
 \end{gathered}
\]
Thus $\langle b_\gamma,n\rangle=a$ is independent of $\gamma$.
Starting a curve at any point at or above $t_0$ and using
\eqref{eq:unittrajectory}, we get
\begin{equation}\label{eq:unitupper}
 |h|\le Ce^{-z/4}\qquad\text{on }E\cap\{z\ge t_0\}.
\end{equation}

For $f_\delta=(h^2+\delta^2)^{1/2}$, $0<\delta<1$, write
$\mathcal P=\Delta-\partial_t$. Since $\mathcal P h=0$,
\[
 \mathcal P f_\delta=\delta^2 f_\delta^{-3}|\nabla h|^2\ge0,\qquad
 |\nabla f_\delta|\le1 .
\]
With $\chi_t,K_E$ as in \eqref{eq:cutend}, $f_\delta$ is uniformly
bounded on $K_E+te_3$. Therefore
\[
 \begin{aligned}
 \mathcal P(\chi_t f_\delta)&\ge
 f_\delta\mathcal P\chi_t+2\langle\nabla\chi_t,\nabla f_\delta\rangle\\
 &\ge-C\mathbf1_{K_E+te_3}.
 \end{aligned}
\]
Since $\chi(p)=1$ and the density at $p$ is one, integrating
\eqref{eq:huisken} from $0$ to $s$ and using \eqref{eq:kernelerror}
gives
\[
 f_\delta(p)\le
 \int_E\chi f_\delta\,\rho_{p+se_3,s}\dd\mu+C\omega(p).
\]
As $0\le f_\delta-|h|\le\delta$, we may let $\delta\downarrow0$
at fixed $s$.
On $\{z<s/2\}$ we have $|X-p-se_3|\ge s/4$ for $s\ge4|p|$, and
$|h(X)|\le |h(p)|+|X-p-se_3|$. Hence \eqref{eq:unitupper} and
\eqref{eq:gausstail} give, for all sufficiently large $s$,
\[
 \begin{aligned}
 \int_{E\cap\{z\ge s/2\}}\chi |h|\rho_{p+se_3,s}\dd\mu
     &\le C\la(M)e^{-s/8},\\
 \int_{E\cap\{z<s/2\}}\chi |h|\rho_{p+se_3,s}\dd\mu
     &\le C\la(M)(|h(p)|+\sqrt s)e^{-s/256}.
 \end{aligned}
\]
Letting $s\to\infty$ gives $|h(p)|\le C\omega(p)$.

Put $\ell=e^{-(r+z(p))/4}\le1$. Since $|X|+z$ is $2$-Lipschitz,
on $B^M_\ell(p)$ we have
\[
 |h|\le Cr^{-1/2}\ell^2,\qquad
 |\nabla^2h|\le|A|\le Cr^{-1/2}.
\]
Taylor's formula along a unit-speed
geodesic of length $\ell$ in the gradient direction gives
\[
 \begin{aligned}
 |\nabla h(p)|&\le
 2\ell^{-1}\sup_{B^M_\ell(p)}|h|+
 \tfrac12\ell\sup_{B^M_\ell(p)}|\nabla^2 h|\\
 &\le C r^{-1/2}\ell.
 \end{aligned}
\]
Since $H^2\le1-\langle n,\nu\rangle^2=|\nabla h|^2$,
this proves \eqref{eq:unitdecay}.

Let $\pi:E\to P$ be orthogonal projection. It is proper since
$E$ is proper and $h$ bounded. For a sufficiently large closed disk
$D\subset P$ we have $\pi(\partial E)\subset D$ and
\[
 J_2\pi=|\langle n,\nu\rangle|=\sqrt{1-|\nabla h|^2}\ge\tfrac12
 \quad\text{on }\pi^{-1}(P\setminus D).
\]
The restriction is a proper local diffeomorphism with nonempty,
open and closed image in $P\setminus D$. It is a finite covering.
Ordering each fiber by $h$ gives global graphs $u_1<\cdots<u_{m_E}$
over $P\setminus D$. With $|h|\le C$ the area formula gives
\[
 \int_E\rho_{se_3,s}\dd\mu
 \ge m_E e^{-(|a|+C)^2/(4s)}
 \int_{P\setminus D}
 \frac{e^{-|q-an-se_3|^2/(4s)}}{4\pi s}\dd\mu_P(q).
\]
The last integral tends to one, so $m_E\le\la_E=1$. The graph has
slope $|\nabla h|/(1-|\nabla h|^2)^{1/2}\to0$. Any other asymptotic
plane would have a defining affine function tending to zero at
infinity on $P$, hence vanishing identically there.
\end{proof}

\subsection{The gap and its equality case}

\startresult
\begin{proof}[Proof of Theorem~\ref{thm:gap}]
Suppose $k\ge2$ and $\la(M)\le k+1$. Lemma~\ref{lem:ends} gives
$\la_i=\la_{E_i}\ge1$ and $\sum_i(\la_i-1)\le1$.
If every $\la_i<2$, Proposition~\ref{prop:endmodels} gives a common
limit along a subsequence. A cylinder would give
$\la(M)=k\sqrt{2\pi/e}>k+1$ since $\sqrt{2\pi/e}>3/2$.

In the planar case each end has mass one. We apply the vertical
flux argument of \cite{LT,GMM2} using Theorem~\ref{thm:unitend}.
On each end write
\[
 X=\xi+(a+u(\xi))n,\qquad \xi\in n^\perp,\qquad
 G=\mathrm{Id}+Du\otimes Du
\]
with induced metric $G$. On $|\xi|=R$ we have $|X|\ge R$ and
$z=-R\cos\theta$, measuring $\theta$ from $-e_3$. Since
$|\nabla h_n|^2=|Du|^2/(1+|Du|^2)$, \eqref{eq:unitdecay} gives
\[
 |Du|^2\le 2|\nabla h_n|^2
       \le CR^{-1}e^{-R(1-\cos\theta)/2}
\]
for large $R$. Cutting the graphs at these circles leaves a compact
region $M_R$. In graph coordinates the divergence theorem gives
\[
 \begin{aligned}
 \int_{M_R}H^2\dd\mu
 &=\int_{M_R}\Delta z\dd\mu\\
 &=\sum_{i=1}^k\int_{|\xi|=R}
  \left\langle \sqrt{\det G}\,G^{-1}e_3,\frac{\xi}{R}\right\rangle
   \dd\ell_0 ,
 \end{aligned}
\]
where $\dd\ell_0$ is Euclidean length in the corresponding base.
The identity term in $\sqrt{\det G}\,G^{-1}=\mathrm{Id}+O(|Du|^2)$
has zero integral on each circle. Since
$1-\cos\theta\ge 2\theta^2/\pi^2$ on $[-\pi,\pi]$, we obtain
\[
 0\le\int_{M_R}H^2\dd\mu
    \le C\int_{-\pi}^{\pi} e^{-R(1-\cos\theta)/2}\dd\theta
    \le C R^{-1/2}.
\]
The regions exhaust $M$. Thus $H\equiv0$, so $M$ is a vertical
plane by Section~\ref{subsec:geometry}, contrary to $k\ge2$.

After relabeling, $\la_k\ge2$. Thus
\[
 1\ge\sum_i(\la_i-1)\ge\la_k-1\ge1,
\]
so $\la_k=2$, $\la_i=1$ for $i<k$ and $\la(M)=k+1$.
By Theorem~\ref{thm:unitend} the ends $E_i$, $i<k$, approach
affine vertical planes. If $P_i$ is the direction space of the $i$th plane, then
$N^{E_i}_{j,1}\to P_i$ by the graphical decay.
Proposition~\ref{prop:endmodels} gives the same limit for all of
them. Take its normal as the $y$-direction.

Write the exterior of $E_1$ as $y=v(x,z)$ over the complement of a
disk, enlarged so that $v$ is defined on its boundary. Extend this
actual height to a bounded continuous function $v$ on the base plane.
Its added graph is compact. By
Lemma~\ref{lem:ends} a connected representative $E'_k\subset E_k$
misses the entire graph. Thus, for some $\sigma\in\{-1,1\}$,
\[
 \sigma(y-v)>0\quad\text{on }E'_k,\qquad
 \inf_{E'_k}\sigma y\ge-\|v\|_\infty .
\]
Since $y$ is bounded on $M\setminus E'_k$, we have
$\inf_M\sigma y>-\infty$. Proposition~\ref{prop:half} applied
to $\sigma y-\inf_M\sigma y$ gives the slab.
\end{proof}

\startresult
\begin{corollary}\label{cor:multi}
\leavevmode
\begin{enumerate}
\item If $\la(M)<3$, then $M$ has exactly one topological end.
\item If $\la(M)=3$ and $M$ has more than one end, then it has two ends
of masses one and two and lies in a slab. In the latter case the
tangent flow at $-\infty$ is a unique plane with multiplicity three.
\end{enumerate}
\end{corollary}
\begin{proof}
Part (i) and the assertions about the ends and the slab in (ii)
follow from Theorem~\ref{thm:gap}.
In the slab case let $S_j\to\infty$ be arbitrary. By \eqref{eq:dissipation},
choose $u_j\in[\log S_j,\log S_j+1]$ with $\mathcal E(u_j)\to0$.
Let $n$ be a unit normal to the boundary planes
and $P=n^\perp$. Since
$\sup_{\N_1^{R^2}}|h_n|=R^{-1}\sup_M|h_n|\to0$,
each limit $V$ in Lemma~\ref{lem:rescale} is supported in $P$.
Write $\mu_V=\theta\,\mathcal H^2\lfloor P$, extending $\theta$
by zero. Then $\HH_V=-X^\perp/2=0$ almost everywhere. For
$e\in P$ and $\phi\in C_c^1(P)$ the tangential first variation gives
\[
 \int_P\theta\,\partial_e\phi\dd\mathcal H^2=0 .
\]
Thus $\theta$ is constant and equals $\int_V\rho_1\dd\mu=3$.
Since $\sqrt\tau\,V=3P$ for every $\tau>0$, Lemma~\ref{lem:rescale}
and the arbitrariness of $S_j$ give convergence to this unique limit,
uniformly on compact time intervals.
\end{proof}

\section{Tangent flows at minus infinity}\label{sec:tangent}

For open $U\subset M$, let $g(U)$ be the supremum of
$\sum_{i=1}^k g(K_i)$ over finite families of pairwise disjoint
compact connected smooth subsurfaces $K_i\subset U$. For $L,R>0$ put
\begin{equation}\label{eq:localg}
 G_L(R)=g\bigl(M\cap\{|Y|<LR,\ R^2/2<z<4R^2\}\bigr).
\end{equation}
If $g(M)<\infty$, then $G_L(R)\le g(M)$ for all $L,R$.

\startresult
\begin{theorem}[Tangent flows at minus infinity and entropy]\label{thm:models}
Suppose $\la(M)<\infty$ and, for each $L>0$, there is a constant
$C_L$ such that $G_L(R)\leq C_LR$ for all sufficiently large $R$.
For every sequence
$R_j\to\infty$ there is a subsequence along which
\[
 R_j^{-1}(M-R_j^2\tau e_3)\longrightarrow N_\tau
\]
weakly as Radon measures, uniformly on compact subintervals of
$\tau>0$. For some integer $m\geq1$, exactly one of the following
possibilities occurs.
\begin{enumerate}
\item For some vertical plane $P$ through the origin,
\[
 N_\tau=mP,\qquad \la(M)=m.
\]
\item For the circle $\Sph^1(\sqrt{2\tau})$ of radius
$\sqrt{2\tau}$ centered at the origin in $(\R e_3)^\perp$,
\[
 N_\tau=m\big(\Sph^1(\sqrt{2\tau})\times\R e_3\big),
 \qquad \la(M)=m\sqrt{2\pi/e}.
\]
\end{enumerate}
Here $mP$ denotes the area measure of $P$ with multiplicity $m$,
and similarly for the cylinder.
\end{theorem}

Since $2\sqrt{2\pi/e}>3$, under the hypotheses of
Theorem~\ref{thm:models} we have
\[
 \la(M)<3\quad\Longrightarrow\quad
 \la(M)\in\{1,\sqrt{2\pi/e},2\}.
\]
Under the same hypotheses, if $\la(M)=3$, every limit is a plane of
multiplicity three.
For $k\ge2$ ends, Corollary~\ref{cor:multi} gives uniqueness
without a genus bound.

\startresult
\begin{lemma}[Local $L^2$ estimate for the second fundamental form]\label{lem:gb}
Let $N$ be a translate and dilation of $M$, and put
$g=g(N\cap B_{2r}(p))$. Then
\[
 \int_{N\cap B_r(p)}|A|^2\dd\mu
 \leq C\left(g+\la(M)+\int_{N\cap B_{2r}(p)}|\HH|^2\dd\mu\right).
\]
\end{lemma}
\begin{proof}
Normalize $p=0$, $r=1$ and set $\Omega_t=N\cap B_t$.
For regular values $t\in[1,2)$ of $d=|X|$, the closure of
$\Omega_t$ is a compact surface with boundary. Put
$b_t=\#\pi_0(\partial\Omega_t)$.
Using $\chi(\Omega_t)=2\#\pi_0(\Omega_t)-2g(\Omega_t)-b_t$ and
$|A|^2=|\HH|^2-2K$, Gauss--Bonnet and Fenchel's theorem \cite{Carmo} give
\[
 \begin{aligned}
 F(t):=\int_{\Omega_t}|A|^2
 &=\int_{\Omega_t}|\HH|^2-4\pi\chi(\Omega_t)
                    +2\int_{\partial\Omega_t} k_g\\
 &\leq\int_{\Omega_2}|\HH|^2+4\pi(2g+b_t)
                  +2\int_{\partial\Omega_t}|k_g|,\\
 2\pi b_t&\leq\int_{\partial\Omega_t}|\kappa|.
 \end{aligned}
\]
For a unit tangent $T$ to $\partial\Omega_t$, the geodesic
curvature $k_g$ and ambient curvature vector $\kappa$ satisfy
\[
 \begin{aligned}
 |k_g||\nabla_N d|&=|\nabla_N^2d(T,T)|\leq t^{-1}+|A|,\\
 |\kappa|&\leq C(1+|A|)/|\nabla_N d|.
 \end{aligned}
\]
Put $w=\min\{1,(2-d)_+\}$ and $D_g=Cg+\int_{\Omega_2}|\HH|^2$. On $\Omega_2$ we have $\int_{\max\{1,d\}}^2 2(2-t)\dd t=w^2$.
Fubini's theorem and the coarea formula \cite{EG} give
\[
 \begin{aligned}
 \int_{\Omega_2} w^2|A|^2
 &=\int_1^2 2(2-t) F(t)\dd t\\
 &\le D_g+C\int_{\Omega_2} w(1+|A|)\\
 &\le D_g+\tfrac12\int_{\Omega_2} w^2|A|^2+C\mu(\Omega_2).
 \end{aligned}
\]
On $\{d=t\}$, $2(2-t)=2w$ for $1<t<2$, and coarea cancels
$1/|\nabla_N d|$ on the regular set. Properness ensures finiteness.
Absorption, $w|_{\Omega_1}=1$ and \eqref{eq:area} give the estimate.
\end{proof}

We next estimate horizontal sections, allowing the expanding
rectangles needed in Section~\ref{sec:sheet}.

\startresult
\begin{lemma}[Horizontal sections]\label{lem:sections}
Let $N$ range over translates of $r^{-1}M$ with $r\to\infty$,
and write $a=|\nabla_N z|$. Let $t=t_r$ be a regular value of $z$.
\begin{enumerate}
\item Suppose the area measures of $N-te_3$ converge locally to
$\mu_\Gamma\otimes\dd z$ for a Radon measure $\mu_\Gamma$ on
the horizontal plane. Then for $0\le\phi\in C_c^1(\R^2)$,
\[
 \int_{N\cap\{z=t\}}\phi(Y)a\dd\ell\longrightarrow
 \int_{\R^2}\phi\dd\mu_\Gamma .
\]
\item Let $D$ be an open subset of the horizontal plane, possibly
depending on $r$, and set $\gamma=N\cap(D\times\{t\})$. Suppose
that $1\le L=o(r)$ and
\begin{equation}\label{eq:goodslice}
 \int_\gamma(1+|A|^2+r^2\nu_3^2)\,\frac{\dd\ell}{a}\le CL .
\end{equation}
For all sufficiently large $r$, every closed component of $\gamma$
has length at least $c/L$.
Fix $d_0>0$ and let $\gamma'$ be the part of the section at
horizontal distance at least $d_0$ from $\partial D$. The vertical
normal component and the planar curvature $\kappa$ satisfy
\[
 \sup_{\gamma'}|\nu_3|\le C_{d_0}\sqrt{L/r},
 \qquad \int_{\gamma'}|\kappa|^2\dd\ell\le C_{d_0} L .
\]
The constants are independent of $r$ and $D$.
\end{enumerate}
\end{lemma}
\begin{proof}
For (i) put $F(u)=\int_{N\cap\{z=u\}}\phi a\dd\ell$ at regular levels.
Let $\xi$ be a nonnegative smooth compactly supported cutoff equal
to one on $W=N\cap(\supp\phi\times(t-1,t+1))$, obtained by translating
a fixed cutoff by $te_3$. By $\Delta_N z=r\nu_3^2$ and \eqref{eq:area},
\[
 r\int_W\nu_3^2\dd\mu
 \le\int_N \xi\Delta_N z\dd\mu
 =-\int_N\langle\nabla_N\xi,\nabla_N z\rangle\dd\mu\le C_\phi .
\]

For regular values $t-1<u<v<t+1$, the divergence theorem applied to
$\phi\nabla_N z$ and Cauchy--Schwarz on $W$ give
\[
 F(v)-F(u)
 =\int_{N\cap\{u<z<v\}}
     (r\phi\nu_3^2-\nu_3\langle D\phi,\nu\rangle)\dd\mu
 \ge -C_\phi r^{-1/2}.
\]
Take $0\le\eta_\pm\in C_c^\infty(\R)$ with $\int\eta_\pm=1$ and
$\supp\eta_\pm\subset\{\sigma:0<\pm\sigma<1\}$. By coarea \cite{EG}
and the convergence of $N-te_3$,
\[
 F_\pm:=\int\eta_\pm(u-t)F(u)\dd u
 =\int_N\eta_\pm(z-t)\phi(1-\nu_3^2)\dd\mu
 \longrightarrow\int_{\R^2}\phi\dd\mu_\Gamma ,
\]
since $\int_W\nu_3^2\dd\mu=O_\phi(r^{-1})$. Integrating the flux
inequality gives
\[
 F_- - C_\phi r^{-1/2}\le F(t)\le F_+ + C_\phi r^{-1/2}.
\]

For (ii), the unit tangent $T$ to $\gamma$ satisfies
$a|\kappa|=|A(T,T)|$ since $\nu-\nu_3e_3\perp T$ and
$|\nu-\nu_3e_3|=a$.
On a closed component $\beta$, Fenchel's theorem \cite{Carmo}
and \eqref{eq:goodslice} yield
\[
 \begin{aligned}
 4\pi^2&\le\left(\int_\beta|\kappa|\dd\ell\right)^2
 \le\left(\int_\beta |A|^2\,\frac{\dd\ell}{a}\right)
      \left(\int_\beta\frac{\dd\ell}{a}\right)\\
 &\le CL\big(\ell(\beta)+CL/r^2\big),
 \end{aligned}
\]
where $1/a=a+\nu_3^2/a$. Thus $\ell(\beta)\ge c/L$ for $L=o(r)$.
By properness and regularity, each $p\in\gamma'$ lies on a simple
subarc in $D$ of length $c_{d_0}/L<\min\{d_0,c/L\}$. For any
subarc $I$ we have
\[
 \osc_I\nu\le\int_I |A|\dd\ell\le C\sqrt{L\ell(I)}.
\]
If $\eta=|\nu_3(p)|>0$, take $I\ni p$ with
$\ell(I)=c_{d_0}\eta^2/L$, reducing $c_{d_0}$ so that
$\inf_I|\nu_3|\ge\eta/2$. By \eqref{eq:goodslice},
\[
 c_{d_0}r^2\eta^4/L\le\int_\gamma r^2\nu_3^2\,\frac{\dd\ell}{a}\le CL .
\]
Hence $\eta\le C_{d_0}\sqrt{L/r}$ and $a\to1$ uniformly on $\gamma'$.
Now $a|\kappa|\le|A|$ gives the curvature bound.
\end{proof}

\startresult
\begin{proof}[Proof of Theorem~\ref{thm:models}]
To select the times in Lemma~\ref{lem:rescale}, for $S=R^2$, $s\in[S,2S]$ and integers $k\ge1$, set
\[
 \mathcal B_k(s)=B_{2k\sqrt s}(se_3),\qquad b_k(s)=g(M\cap \mathcal B_k(s)).
\]
The function $b_k$ is lower semicontinuous since compact subsurfaces
of $M\cap \mathcal B_k(s)$ persist for nearby $s$. For $R$ large depending
on $k$, these balls lie in $\{|Y|<4kR,\ R^2/2<z<4R^2\}$.
Put $d=8kR$ and $\sigma_i=S+a+id$. For each $0\le a<d$, the balls
$\mathcal B_k(\sigma_i)$, $i\ge0$, $\sigma_i\le2S$, are disjoint. Thus
\[
 \int_S^{2S} b_k(s)\dd s
 =\int_0^d\sum_{i\ge0:\,\sigma_i\le2S} b_k(\sigma_i)\dd a
 \le d\,G_{4k}(R)\le C_k S .
\]
Pass to a subsequence so this holds at $S_j=R_j^2$ for $1\le k\le j$,
with $C_k\ge1$. Define
\[
 J_j=\{s\in[S_j,2S_j]: b_k(s)\le 2^{k+2}C_k,\ 1\le k\le j\}.
\]
Chebyshev's inequality gives
\[
 |J_j|\ge S_j\left(1-\sum_{k=1}^j2^{-k-2}\right)\ge\tfrac34 S_j .
\]
Hence by \eqref{eq:dissipation},
\[
 \frac1{|J_j|}\int_{J_j}\mathcal E(\log s)\dd s
 \le\frac83\int_{\log S_j}^{\log(2S_j)}\mathcal E(u)\dd u=o(1).
\]
Choose $s_j\in J_j$ with $\mathcal E(\log s_j)=o(1)$. Set
$u_j=\log s_j$, $r_j=\sqrt{s_j}$ and $N_j=V_{u_j}$. Then
$g(N_j\cap B_{2k})=b_k(s_j)\le2^{k+2}C_k$ for $k\le j$.

By Lemma~\ref{lem:rescale}, along a subsequence $N_j$ converges in
the varifold topology to $V=\Gamma\times\R e_3$ with $\int_V\rho_1\dd\mu=\la(M)$,
where $\Gamma$ is an integral $1$-varifold in $(\R e_3)^\perp$
(see also \cite{SW}). Testing Gaussian stationarity with $\eta(z)Z(Y)$, where
$\eta\in C_c^1(\R)$ satisfies $\int\eta e^{-z^2/4}\dd z=1$, gives
\[
 \int_\Gamma\left(\diver_\Gamma Z-\tfrac12\langle Y,Z\rangle\right)
 e^{-|Y|^2/4}\dd\mu_\Gamma=0
 \qquad (Z\in C_c^1(\R^2;\R^2)).
\]

Fix $q\in\supp\Gamma$, horizontal disks $D_0\Subset D_1\Subset D$
centered at $q$, and an integer
$k$ with $D\times(-1,1)\subset B_k$. Lemma~\ref{lem:rescale}
gives $\int_{N_j\cap B_{2k}}|\HH_j|^2\dd\mu_j\le C_k(1+\mathcal E(u_j))$.
By Lemma~\ref{lem:gb}, $\HH_j=r_j\nu_3\nu$ and the genus bound,
\[
 \int_{N_j\cap(D\times(-1,1))}(1+|A_j|^2+r_j^2\nu_3^2)\dd\mu_j\le C_k.
\]
Set $a_j=|\nabla_{N_j}z|$. Apply coarea \cite{EG} on $\{a_j>0\}$ and discard
the null set of critical values \cite{Lee}. We obtain a regular
$t_j\in(-1,1)$ with
\[
 \gamma_j=N_j\cap(D\times\{t_j\}),\qquad
 \int_{\gamma_j}(1+|A_j|^2+r_j^2\nu_3^2)\,\frac{\dd\ell}{a_j}\le C_k .
\]
Identify $\gamma_j$ with its horizontal projection.
By \eqref{eq:goodslice} and Lemma~\ref{lem:sections}(ii) with $L=1$,
every closed component has length $\ge c>0$ and
\[
 \ell(\gamma_j)\le C,\qquad
 \sup_{\gamma_j\cap D_1}|1-a_j|=o(1),\qquad
 \int_{\gamma_j\cap D_1}|\kappa_j|^2\dd\ell\le C .
\]
Every convergent subsequence of the shifts $t_j$ gives the same
limit $V$ for $N_j-t_je_3$ by vertical invariance. Thus
Lemma~\ref{lem:sections}(i) yields, for $0\le\phi\in C_c^1(D_1)$,
\[
 \int_{\gamma_j}\phi\dd\ell
 =\int_{\gamma_j}\phi a_j\dd\ell+o(1)
 \longrightarrow\int_\Gamma\phi\dd\mu_\Gamma .
\]

Since $q\in\supp\Gamma$, we can choose $p_j\in\gamma_j$ with
$p_j\to q$. For $0<2\ell_0<\min\{c,\dist(D_0,\partial D_1)\}$,
properness and the loop length bound give unit-speed arcs
$\beta_j:[-\ell_0,\ell_0]\to\gamma_j\cap D_1$ with $\beta_j(0)=p_j$.
Since
\[
 \|\beta_j''\|_{L^2}\le C,\qquad
 |\beta_j'(s)-\beta_j'(t)|\le C|s-t|^{1/2},
\]
a subsequence converges in $C^1$ and weakly in $W^{2,2}$ to $\beta$.
Rotate about the origin so $\beta'(0)=e_1$, and write
$q=(x_q,y_q)$, $Q_d=q+(-d,d)^2$.

For some $Q_{4d}\Subset D_1$ and all large $j$, every tangent
$T=(T_x,T_y)$ to $\gamma_j$ in $Q_{4d}$ satisfies
$|T_y|\le |T_x|/8$. Otherwise the same compactness argument at
points $p'_j\to q$ with $8|T_y|>|T_x|$ gives, along a subsequence, arcs
$\tilde\beta_j\to\tilde\beta$ in $C^1$ with
\[
 \tilde\beta(0)=\beta(0),\qquad
 |\det(\beta'(0),\tilde\beta'(0))|\ge1/\sqrt{65}.
\]
The transverse zero of $(s,t)\mapsto\beta(s)-\tilde\beta(t)$
persists under $C^1$ perturbations, contradicting embeddedness of
$\gamma_j$.

Put $I_d=[x_q-2d,x_q+2d]$ and
\[
 m_j=\#\{(x_q,y)\in\gamma_j:|y-y_q|<2d\}.
\]
By properness and the slope bound each such point extends to a
graph over $I_d$ in $Q_{4d}$, since $2d+2d/8<4d$.
Every component of $\gamma_j\cap Q_{4d}$ meeting $Q_d$ reaches
this central segment since
$d+d/8<2d$. The graphs are disjoint, so
$4dm_j\le\ell(\gamma_j)\le C$. Pass to a subsequence with
$m_j=m_0$ and order the graphs $u_{j,1}<\cdots<u_{j,m_0}$. By
$|u_{j,i}''|=(1+(u_{j,i}')^2)^{3/2}|\kappa_j|$, we may assume
\[
 \begin{gathered}
 u_{j,i}\to u_i\ \text{in }C^1(I_d),\qquad
 u_{j,i}\rightharpoonup u_i\ \text{in }W^{2,2}(I_d),\\
 u_1\le\cdots\le u_{m_0}.
 \end{gathered}
\]
Testing in $Q_d$ gives $\mu_\Gamma=\sum_i\mu_{\operatorname{graph}u_i}$
there, hence equality of the rectifiable varifolds. Shrink to
$Q_\delta$ to exclude graphs missing $q$. The remaining graphs
satisfy $u_i(x_q)=y_q$ and $|u_i(x)-y_q|\le|x-x_q|/8$.

For the remaining indices put $W_i=\sqrt{1+(u_i')^2}$,
$\omega_i=e^{-(x^2+u_i^2)/4}$. Gaussian stationarity with
$Z=(0,\zeta)$, $\zeta\in C_c^1(Q_\delta)$, reads
\[
 \sum_i\int_{x_q-\delta}^{x_q+\delta}\omega_i
 \left(\frac{u_i'}{W_i}\frac{d}{dx}\zeta(x,u_i(x))
       -\frac{u_iW_i}{2}\zeta(x,u_i(x))\right)\dd x=0 .
\]
Integrate by parts using
\[
 \left(\frac{u_i'}{W_i}\right)'=\frac{u_i''}{W_i^3},\qquad
 \omega_i'=-(x+u_iu_i')\omega_i/2.
\]
Product tests
$\zeta(x,y)=\phi(x)\psi(y)$ with $\psi$ in a countable family
dense in $C_c^1(y_q-\delta,y_q+\delta)$ in the uniform norm give,
for almost every $x\in(x_q-\delta,x_q+\delta)$,
\[
 \sum_i\frac{\omega_i}{W_i}
 \left(\frac{u_i''}{W_i^2}+\frac{u_i-xu_i'}2\right)
 \delta_{u_i(x)}=0 .
\]
An absolutely continuous function has zero derivative almost
everywhere on its zero set. Applying this to $u_i-u_k$ and then
to $u_i'-u_k'$ yields
\[
 (u_i',u_i'')=(u_k',u_k'')\quad\text{a.e.\ on }\{u_i=u_k\}.
\]
Thus coefficients at the same atom agree and sum to zero. Each
graph satisfies
\[
 u_i''=-\tfrac12(1+(u_i')^2)(u_i-xu_i')\quad\text{a.e.}
\]
Continuity of the right-hand side gives $C^2$ regularity, then
smoothness by differentiation. Since $u_i\le u_k$ for $i<k$ and
$u_i(x_q)=u_k(x_q)=y_q$, we have $u_i'(x_q)=u_k'(x_q)$.
Uniqueness for this ODE makes all remaining graphs identical.
Hence $\supp\Gamma$ is smooth and embedded with locally constant
integer multiplicity.

Lemma~\ref{lem:curves} identifies $\Gamma$ and its Gaussian length.
Lemma~\ref{lem:rescale} gives the asserted convergence of
$\N_\tau^{S_j}$ uniformly on compact time intervals.
\end{proof}

\Needspace{9\baselineskip}
\section{Smooth convergence to a double plane}\label{sec:sheet}
At entropy two we seek a horizontal direction in which the Gaussian
second moment stays bounded in the original scale.

\Needspace{14\baselineskip}
\begin{theorem}[Slab rigidity at entropy two]\label{thm:width}
Suppose $g(M)<\infty$ and $\la(M)=2$.
\begin{enumerate}
\item There is a unique horizontal unit vector $n$, up to sign,
such that
\[
                    \sup_{s\geq 1} I(s,n)<\infty .
\]
\item For this $n$, the numbers $a=\inf_M h_n$ and $b=\sup_M h_n$
are finite and $a<h_n<b$ on $M$.
\item The rescalings $R^{-1}(M-R^2 e_3)$ converge locally
smoothly with multiplicity two to $n^\perp$ as $R\to\infty$.
\item As $s\to\infty$,
\begin{equation}\label{eq:atoms}
 (h_n)_\#\big(\rho_s\dd\mu_{M_{-s}}\big)
       \ \rightharpoonup\ \delta_a+\delta_b .
\end{equation}
\end{enumerate}
\end{theorem}

We prove Theorem~\ref{thm:width} in Section~\ref{sec:means}. First we
separate the sheets on growing rectangles.

Throughout Sections~\ref{sec:sheet}--\ref{sec:means} we assume
$g=g(M)<\infty$ and $\la(M)=2$. By Section~\ref{subsec:geometry} and
Corollary~\ref{cor:multi}, $M$ is orientable and has one end.
The classification of noncompact surfaces \cite{Richards} gives
a connected compact core $\mathcal C$ and a homeomorphism
\[
 \Psi:M\setminus\operatorname{int}\mathcal C
       \longrightarrow \R^2\setminus B_1(0),\qquad
 \Psi(\partial\mathcal C)=\partial B_1(0).
\]

\Needspace{9\baselineskip}
\begin{proposition}[Uniform estimates for the two sheets]\label{prop:strip}
Let $R\to\infty$ along a sequence and $S=R^2$. Take orthonormal
horizontal coordinates $(x,y)$, possibly depending on $R$. Assume that
$\N^S_\tau\to2\{y=0\}$ in area measures locally uniformly on compact
subintervals of $\tau>0$. Suppose $K=K_R\geq5$ and
$\eps=\eps_R\to0$ satisfy
\begin{equation}\label{eq:strip}
 \begin{gathered}
 K=o(R),\qquad K\eps\longrightarrow0,\\
 \Sigma_R\cap\{|x|<10K,\ |y|<3,\ R/8<z<5R\}
       \ \subset\ \{|y|\leq\eps\}.
 \end{gathered}
\end{equation}
Then the following hold for all sufficiently large $R$.
\begin{enumerate}
\item For $1/2\leq\tau\leq3$, the portion of $\N^S_\tau$ over
$|x|,|w|\leq 2K$ with $|y|<1$ consists of two ordered smooth graphs
\[
                    y=v_S^-(x,w,\tau)<v_S^+(x,w,\tau)
\]
where $w=z-R\tau$ on $\Sigma_R$.
\item On interior parabolic cylinders of sufficiently small fixed
radius, all derivatives of the graph functions are bounded independently
of $R,K$ and the center. Moreover, $|Dv_S^\pm|\le C\sqrt{\eps}$,
and the graph functions converge smoothly to zero on compact subsets.
\end{enumerate}
\end{proposition}

\begin{proof}
In fact $\eps>0$ for all large $R$. Otherwise along a subsequence,
\eqref{eq:strip} gives $\N^S_1\cap B_1\subset\{y=0\}$. Embeddedness
then gives, for $0\le\phi\in C_c(B_1)$,
\[
 \int_{\N^S_1}\phi\dd\mu\le\int_{\{y=0\}}\phi\dd\mu,
\]
contrary to convergence to the double plane. Write $A_R,\HH_R,\mu_R$
for the second fundamental form, mean curvature vector and area measure
on $\Sigma_R$ or its translates, and
$\nu_x=\langle\nu,e_x\rangle$, $\nu_y=\langle\nu,e_y\rangle$ for the
normal components in the chosen horizontal coordinates.
On $\Sigma_R$ set $\sys_R=\Delta+R\nabla z\cdot\nabla$. The scaled
translator equation gives
\begin{equation}\label{eq:scaled}
 \begin{gathered}
 \HH_R=R\nu_3\nu,\qquad \Delta z=R\nu_3^2,\qquad
 \nabla x\cdot\nabla z=-\nu_x\nu_3,\\
 \sys_R x=0,\qquad \sys_R z=R .
 \end{gathered}
\end{equation}
Let $U$ denote the portion of $\Sigma_R$ in \eqref{eq:strip}.
All sections below are restricted to $|y|<1$. For large $R$,
$U\subset\{|y|\le\eps\}$ with $\eps<1/2$.

Cover $U$ by $O(R/K)$ balls of radius $CK$. By \eqref{eq:area},
$\mu_R(U)\le CKR$. Choose a smooth cutoff
\[
 0\le\chi=\chi_1(x/K)\chi_2(z/R)\chi_3(y)\le1
\]
supported in the box defining $U$, with $\chi_3=1$ for $|y|\le2$.
Take $\chi=1$ on $|x|\le8K$, $|y|\le2$, $R/5\le z\le9R/2$.
On $\Sigma_R$ the strip condition gives
\[
 \partial_y\chi=0,\qquad
 |\partial_x\chi|\le C/K,\qquad |\partial_z\chi|\le C/R.
\]

Testing $\Delta z=R\nu_3^2$ with $\chi^2$ gives
\[
 \begin{aligned}
 R\int\chi^2\nu_3^2
 &=-2\int\chi\nabla\chi\cdot\nabla z\\
 &\leq \frac{C}{K}\int_{\supp\chi}|\chi\nu_x\nu_3|
                +\frac C R\mu_R(\supp\chi)\\
 &\leq \frac R2\int\chi^2\nu_3^2+C/K+CK .
 \end{aligned}
\]
Here Young's inequality bounds the error from the $x$ derivative
by $C\mu_R(U)/(RK^2)\le C/K$. Thus \eqref{eq:scaled} gives
\begin{equation}\label{eq:stripest}
  \int_{\Sigma_R\cap\{|x|<8K,\ |y|<2,\ R/5<z<9R/2\}}
            |\HH_R|^2\dd\mu_R \le CKR .
\end{equation}
Set
\[
 U'=\{|x|<7K,\ |y|<1,\ R/4<z<4R\}\cap\Sigma_R .
\]
Cover $U'$ by $O(KR)$ balls $B_i$ of small fixed radius whose doubles have
bounded overlap and lie in the preceding box. Lemma~\ref{lem:gb} gives
\begin{equation}\label{eq:stripA}
 \begin{aligned}
 \int_{U'}|A_R|^2
 &\leq C\sum_i\left(g+\la(M)+\int_{2B_i\cap\Sigma_R}|\HH_R|^2\right)\\
 &\leq CKR.
 \end{aligned}
\end{equation}

Set $a=|\nabla z|$, $I_-=(R/4,R/3)$ and $I_+=(7R/2,4R)$.
By \eqref{eq:stripest}, \eqref{eq:stripA} and coarea \cite{EG}
on $\{a>0\}$,
\[
 \int_{I_\pm}\int_{\{z=t,\,|x|<7K\}}
 (1+|A_R|^2+R^2\nu_3^2)\,\frac{\dd\ell}{a}\dd t
 \leq CKR .
\]
Since $|I_\pm|\geq cR$, we can choose regular levels
$T_\pm\in I_\pm$ with
\begin{equation}\label{eq:longslice}
 \int_{\{z=T_\pm,\ |x|<7K\}}
          (1+|A_R|^2+R^2\nu_3^2)\,\frac{\dd\ell}{a}\leq CK.
\end{equation}
Apply Lemma~\ref{lem:sections}(ii) with $r=R$, $L=K$ and
$D=(-7K,7K)\times(-1,1)$. On the sections $z=T_\pm$ with
$|x|\le13K/2$ we have $\dist((x,y),\partial D)\ge1/2$. Hence
$a\to1$ uniformly, and on every subarc $\alpha$ in $|x|\le13K/2$
the unit tangent
$T$ satisfies
\[
 \osc_\alpha T\le\int_\alpha|\kappa|\dd\ell
    \le C\sqrt{K\ell(\alpha)}.
\]
By properness and the loop bound $c/K$, each point with $|x|\le6K$
lies on such an arc of length $c'/K$. If $|T_y|=\eta>0$ there,
then $T_y$ has constant sign and $|T_y|\ge\eta/2$ on a subarc
$\alpha$ of length $c\eta^2/K$. Thus
\[
 c'\eta^3/K\le\left|\int_\alpha T_y\dd\ell\right|
 \le\osc_\alpha y\le2\eps .
\]
For $x\in J=(-6K,6K)$ we have $|T_y|\le C(K\eps)^{1/3}=o(1)$.
Since the sections miss $|y|=1$, the maps
\[
 x:\gamma_\pm=\Sigma_R\cap\{x\in J,\ |y|<1,\ z=T_\pm\}
     \longrightarrow J
\]
are proper local diffeomorphisms. Each $\gamma_\pm$ consists of
$m_\pm$ graphs over $J$, with $m_\pm<\infty$.

Take $0\le\psi,\zeta\in C_c^\infty((-1,1))$ with $\int\psi=1$
and $\zeta=1$ near zero. For $t=T_\pm$ the measures of
$\Sigma_R-te_3=\N^S_{t/R}$ converge to $2\{y=0\}$ by uniformity
on $[1/4,4]$. Since $a/|T_x|\to1$ uniformly and $\zeta=1$ on
$\gamma_\pm$ for large $R$, Lemma~\ref{lem:sections}(i) gives
\[
 2+o(1)=\int_{\gamma_\pm}\psi(x)\zeta(y)a\dd\ell
       =m_\pm(1+o(1)).
\]
Thus $m_-=m_+=2$ for large $R$. Write the two points of
$\gamma_\pm$ over $u\in J$ as $p_\pm^1(u),p_\pm^2(u)$ in increasing
order of $y$.

Set
\[
 \begin{gathered}
 \mathcal S=\Sigma_R\cap\{x\in J,\ |y|<1,\ T_-\le z\le T_+\},\\
 L_u=\mathcal S\cap\{x=u\}.
 \end{gathered}
\]
Since $T_->R/4$, $\mathcal S$ misses $\mathcal C_R=R^{-1}\mathcal C$
for large $R$. In the annular coordinates $\Psi_R(p)=\Psi(Rp)$,
let $D_\gamma$ be the bounded component of
$\R^2\setminus\Psi_R(\gamma)$ for a piecewise smooth Jordan curve
$\gamma\subset\mathcal S$ \cite{Munkres}. The disk $\overline{B}_1(0)$
lies on one side of $\Psi_R(\gamma)$. Hence $\gamma$ bounds the
compact subsurface
\[
 C_\gamma=
 \begin{cases}
 \Psi_R^{-1}(\overline{D_\gamma}),&
       \overline{B}_1(0)\cap D_\gamma=\varnothing,\\
 \Psi_R^{-1}(\overline{D_\gamma}\setminus B_1(0))\cup\mathcal C_R,&
       \overline{B}_1(0)\subset D_\gamma .
 \end{cases}
\]
In the second case the two subsurfaces meet along $\partial\mathcal C_R$.

For a regular value $u\in J$ of $x$, a closed component $\gamma$
of $L_u$ would give $\sys_R x=0$ on $C_\gamma$ and $x=u$ on
$\partial C_\gamma$. The maximum principle \cite{GT} would force
$x\equiv u$ on $C_\gamma$, contradicting regularity along $\gamma$.

Almost every $u\in J$ is regular by Sard's theorem \cite{Lee}.
For each such $u$, properness, \eqref{eq:strip} and transversality
to $\gamma_\pm$ make $L_u$ a compact one-manifold with
\[
 \partial L_u=\{p_-^1(u),p_-^2(u),p_+^1(u),p_+^2(u)\}.
\]
Its two disjoint arcs in the $(y,z)$-rectangle have one of two
pairings. We suppress $u$ in the endpoints.
\begin{enumerate}
\item The arcs join $p_-^i$ to $p_+^i$ for $i=1,2$. The opposite
order would give alternating endpoints on the boundary, forcing
an intersection by the Jordan curve theorem.
\item The arcs join $p_-^1$ to $p_-^2$ and $p_+^1$ to $p_+^2$.
\end{enumerate}
For regular $u<v$ in $J$ consider the compact surface with corners
\[
 \Omega[u,v]=\mathcal S\cap\{u\le x\le v\}.
\]
If $L_u,L_v$ have the same type, then
$\partial\Omega[u,v]=\Gamma_1\sqcup\Gamma_2$ consists of two
piecewise smooth Jordan curves. In case (i) each contains one
top and one bottom arc. In case (ii) one contains both bottom
arcs and the other both top arcs.

Let $\Omega_i$ be the component containing $\Gamma_i$, and set
$C_i=C_{\Gamma_i}$. By \eqref{eq:scaled} and the strong maximum
principle, $u<x<v$ in $\operatorname{int}C_i$. Thus along the
interior of a vertical edge, $C_i$ and $\Omega_i$ lie locally on
the same side of the regular level curve. In particular,
\[
 \operatorname{int}\Omega_i\cap\operatorname{int}C_i\ne\varnothing,
 \qquad \operatorname{int}\Omega_i\cap\partial C_i=\varnothing .
\]
The interior of $\Omega_i$ is connected, since paths can be pushed
off the boundary in half-disk and quadrant charts. It follows that
$\operatorname{int}\Omega_i\subset\operatorname{int}C_i$ and
$\Omega_i\subset C_i$. If $\Omega_1=\Omega_2$, then
$\Gamma_2\subset C_1\setminus\Gamma_1=\operatorname{int}C_1$,
although $\Gamma_2$ meets $x=u$. This is impossible. A component
without boundary would be compact and both open and closed in the
connected noncompact surface $\Sigma_R$. Hence
\[
 \Omega[u,v]=\Omega_1\sqcup\Omega_2,\qquad \partial\Omega_i=\Gamma_i .
\]

Choose regular values
\[
 u\in(-6K,-11K/2),\qquad v\in(-7K/2,-3K).
\]
If $L_u,L_v$ both have type (ii), let $\Omega$ be the component of
$\Omega[u,v]$ containing both bottom arcs and put $m=(u+v)/2$.
By \eqref{eq:scaled} the function
\[
 W=z-\frac R2(x-m)^2
 \quad\text{satisfies}\quad
 \sys_R W=R(1-|\nabla x|^2)=R\nu_x^2\ge0 .
\]
On $z=T_-$ we have $W\le T_-$. On the rest of $\partial\Omega$,
\[
 W\le T_+-\frac R8(v-u)^2<T_-
\]
since $v-u>2K\ge10$ and $T_+-T_-<4R$. Thus $\max_\Omega W\le T_-$.
At $p_-^1(m)$ we have $dz\ne0$ and $dx|_{T\gamma_-}\ne0$, so
$(x,z)$ are local coordinates. For small $h>0$ the point with
$(x,z)=(m,T_-+h)$ lies in $\Omega$ and has $W=T_-+h$, a contradiction.

At least one section has type (i). Repeating the argument in the
reflected intervals, we obtain two sections of type (i) at levels
$u,v$ with $-6K<u<-3K$ and $3K<v<6K$. For these levels set
\[
 Q=[u,v]\times[T_-,T_+],\qquad \Pi(x,y,z)=(x,z).
\]
Label the components of $\Omega[u,v]$ by their bottom arcs.
For each regular $\xi\in(u,v)$,
\[
 \partial(\Omega_i\cap L_\xi)=\{p_-^i(\xi),p_+^i(\xi)\}.
\]
The arc joining these points meets every intermediate height.
By density of regular values and compactness of $\Omega_i$,
$\Pi(\Omega_i)=Q$ for $i=1,2$.

\Needspace{6\baselineskip}
At backward time $\tau$, write
\[
 \begin{gathered}
 \Omega_i(\tau)=\Omega_i-R\tau e_3,\\
 Q_\tau=\Pi(\Omega_i(\tau))=[u,v]\times[T_- - R\tau,T_+ - R\tau].
 \end{gathered}
\]
The pieces move with forward velocity $Re_3$. Consider the open set
\[
 \mathcal U=\{(x,y,w,-\tau): |x|,|w|<5K/2,\ |y|<1/2,\,
                                  9/20<\tau<13/4\}.
\]
Fix $Z=(p,-\tau)\in\mathcal U$ with $p\in\Omega_1(\tau)$ and
$0<r_0<d=1/10$. For $0\le s\le r_0^2$ the horizontal and vertical
distances from $\Pi(p)$ to the sides of $Q_{\tau+s}$ are at least
$K/2$ and
\[
 R\min\{9/20-1/3,\ 7/2-13/4-r_0^2\}-5K/2\longrightarrow\infty ,
\]
respectively. Since $\Pi(\partial\Omega_i(\tau+s))\subset\partial Q_{\tau+s}$,
\[
 B_{2d}(p)\cap\partial\Omega_i(\tau+s)=\varnothing,\qquad
 B_d(\Pi(p))\subset Q_{\tau+s}.
\]
The pieces are compact, so their tracks are relatively closed and have
no spatial boundary in $B_{2d}(p)\times[-\tau-r_0^2,-\tau]$.

Put $\Theta_i(Z,r)=\int_{\Omega_i(\tau+r^2)}\rho_{p,r^2}\dd\mu$.
On the second piece, $|y-p_y|\le2\eps$. The area formula \cite{EG}
with $J_2\Pi\le1$ gives
\[
 \begin{aligned}
 \Theta_2(Z,r_0)
 &\geq \int_{B_d(\Pi(p))}
       \frac{e^{-\eps^2/r_0^2}}{4\pi r_0^2}
       e^{-|q-\Pi(p)|^2/(4r_0^2)}\dd q\\
 &=e^{-\eps^2/r_0^2}\bigl(1-e^{-d^2/(4r_0^2)}\bigr).
 \end{aligned}
\]
Since $\Theta_1(Z,r_0)+\Theta_2(Z,r_0)\le\la(M)=2$,
\eqref{eq:localdensity} with $s_0=r_0^2$ gives, for $0<r\le r_0$,
\[
 \begin{aligned}
 \Theta_1(Z,r)
 &\le 2-e^{-\eps^2/r_0^2}\bigl(1-e^{-d^2/(4r_0^2)}\bigr)\\
 &\quad+C(1+r_0^2/d^2)e^{-d^2/(8r_0^2)} .
 \end{aligned}
\]
The same estimate holds with the pieces interchanged. For
$0<\alpha<1$ let $\eps_W$ be the constant in White's local
regularity theorem~\cite{White}. Choose $r_0$ so that
\[
 e^{-d^2/(4r_0^2)}+C(1+r_0^2/d^2)e^{-d^2/(8r_0^2)}
         <\eps_W/2 ,
\]
then $R$ so large that $1-e^{-\eps^2/r_0^2}<\eps_W/2$.
On each track
\[
 \mathcal M_i=\{(p,-\tau):p\in\Omega_i(\tau),\ \tau>0\}
\]
we obtain
\[
 \Theta_i(Z,r)\le1+\eps_W
 \qquad(Z\in\mathcal M_i\cap\mathcal U,\ 0<r\le r_0).
\]

For $Z=(p,-\tau)\in\mathcal M_i$ with
$|x|,|w|\le19K/8$, $|y|\le1/4$ and $1/2\le\tau\le3$ take
\[
 \mathcal P=B_\delta(p)\times(-\tau-\delta^2,-\tau+\delta^2)
     \subset\mathcal U,\qquad \delta=r_0/4 .
\]
The projection distances at $s=0$ exclude the spatial boundaries
of both tracks from $\mathcal U$. Compactness of $\Omega_i$ makes
each track relatively closed there. Thus $\mathcal M_i\cap\mathcal P$
is a smooth proper flow in $\mathcal P$.
For $Z'$ on this flow and $0<r<\dist_{\rm par}(Z',\mathcal P^c)\le 2\delta$, the Gaussian
density ratio satisfies
\[
 \Theta(\mathcal M_i\cap\mathcal P,Z',r)\le\Theta_i(Z',r)\le1+\eps_W .
\]
White's theorem \cite{White} gives uniform local $C^{2,\alpha}$
graphical bounds at $Z$. The graphical bootstrapping in the proof
of Proposition~\ref{prop:endmodels} gives
$|\nabla^m A_R|(Z)\le C_m$ for all $m\ge0$.

For $1/2\le\tau\le3$ set
\[
 D_R=(-9K/4,9K/4)^2,\qquad
 E_\tau=\N^S_\tau\cap\Pi^{-1}(D_R)\cap\{|y|<1\}.
\]
Since $K=o(R)$, $\dist(D_R,\partial Q_\tau)\ge K/2$ for large $R$
and $D_R\subset Q_\tau$. Thus
\[
 E_\tau=(\Omega_1(\tau)\sqcup\Omega_2(\tau))\cap\Pi^{-1}(D_R)
 \subset\{|y|\le\eps\}.
\]
At $p\in E_\tau$ with $\nabla y(p)\ne0$ take the unit-speed geodesic
$\gamma$ on the complete translated surface $\N^S_\tau$, with
$\gamma(0)=p$ and $\gamma'(0)=\nabla y(p)/|\nabla y(p)|$.
For $0\le l\le\sqrt\eps$ we have $|\gamma(l)-p|\le\sqrt\eps$.
Since the projected distance to its boundary is at least $K/2$,
$\gamma$ stays on the same piece in $|x|,|w|\le19K/8$, $|y|\le\eps$.
Taylor's formula and $|\nabla^2 y|\le |A_R|$ give
\[
 \sqrt\eps\,|\nabla y(p)|\le
 |y(\gamma(\sqrt\eps))-y(p)|+C\eps\le(2+C)\eps .
\]
Consequently, on $E_\tau$,
\[
 J_2\Pi=|\nu_y|=\sqrt{1-|\nabla y|^2}=1+O(\eps)>0 .
\]
For each compact $F\subset D_R$,
\[
 E_\tau\cap\Pi^{-1}(F)
   =(\Omega_1(\tau)\sqcup\Omega_2(\tau))\cap\Pi^{-1}(F)
\]
is compact. Thus $\Pi:E_\tau\to D_R$ is a proper local diffeomorphism,
hence a finite covering of the connected rectangle. Both pieces
project onto $Q_\tau$, so each fiber has $m_{R,\tau}\ge2$ points.

The area formula over the unit disk gives, for any $r>0$,
\[
 2\ge\int_{\N^S_\tau}\rho_{r^2}\dd\mu
 \ge m_{R,\tau}e^{-\eps^2/(4r^2)}
              \bigl(1-e^{-1/(4r^2)}\bigr).
\]
Fix $r$ with $1-e^{-1/(4r^2)}>3/4$. For large $R$ the product
exceeds $2/3$ uniformly in $\tau$, so $m_{R,\tau}=2$.
The inverse function theorem with parameter $\tau$ gives two smooth
graphs, globally ordered by $y$, with slopes
$|Dv_S^\pm|=|\nabla y|/|\nu_y|\le C\sqrt\eps$.
For $v=v_S^\pm$, the graph equation is
\[
 \partial_\tau v+
 \left(\delta_{ij}-\frac{v_i v_j}{1+|Dv|^2}\right)v_{ij}=0 .
\]
Writing $t=-\tau$ and using the same $a^{ij}$ as in the proof of
Proposition~\ref{prop:endmodels}, we have
\[
 \tfrac12\mathrm{Id}\le (a^{ij}(Dv))\le\mathrm{Id},\qquad
 |D^2v|\le(1+|Dv|^2)^{3/2}|A_R|,\qquad |v_t|\le C|D^2v|.
\]
Spatial difference quotients with step $|t-s|^{1/2}$ on smaller
fixed cylinders give a uniform $1/2$-H\"older bound in time for $Dv$.
Thus $(a^{ij}(Dv))$ has uniformly bounded parabolic $C^\alpha$ norm.
Interior Schauder estimates~\cite{Lieberman} and the same graphical
bootstrapping bound all derivatives on fixed interior cylinders.
Since $|v_S^\pm|\le\eps$, we have
$v_S^\pm\to0$ in $C^\infty_{\rm loc}$.
\end{proof}

\startresult
\begin{corollary}[Local smooth convergence with multiplicity two]\label{cor:fixed}
Suppose $\N_\tau^{S_j}$ converges as $S_j\to\infty$ to a plane with
multiplicity two in the sense of Theorem~\ref{thm:models}. Along
the same subsequence, the convergence is smooth with multiplicity two
on compact subsets of $\R^3\times(0,\infty)$. This also holds after
rotations converging to the identity.
\end{corollary}
\begin{proof}
Set $y=h_n$ for a unit normal $n$ to the limiting plane and
write $S=S_j$. By measure convergence and \eqref{eq:gausstail},
for $0<\tau_1<\tau_2<\infty$,
\[
 \sup_{\tau_1\le\tau\le\tau_2}\frac{I(2S\tau,n)}S
   =\sup_{\tau_1\le\tau\le\tau_2}\int_{\N^S_{2\tau}}y^2\rho_{2\tau}\dd\mu=o(1).
\]
At $p=\sqrt S\,X\in M_{-S\tau}$, \eqref{eq:center} gives
\[
 y(X)^2\le C S^{-1} I(2S\tau,n)e^{|X|^2/(6\tau)}.
\]
Thus $y=o(1)$ on compact space-time sets. Taking $\tau=z/R$ and
$X=(x,y,0)$ for $(x,y,z)\in\Sigma_R$ in \eqref{eq:strip} gives
the strip condition for each fixed $K\ge5$. Proposition~\ref{prop:strip}
applies on $[1/2,3]$. The identity
$\N^{cS}_\tau=c^{-1/2}\N^S_{c\tau}$ extends the conclusion to
$[\tau_1,\tau_2]$ by a finite cover. Rotations tending to the identity preserve
local smooth convergence.
\end{proof}

\section{A uniform bound for the transverse second moment}\label{sec:moment}
The limiting plane may depend on the sequence of scales. To select
a normal, we minimize the Gaussian second moment over horizontal
directions. Set
\[
 \begin{aligned}
 Q(s)&=\int_{M_{-s}}Y\otimes Y\,\rho_s\dd\mu,\\
 m(s)&=\min_{n\in(\R e_3)^\perp,\,|n|=1} I(s,n)=I(s,n_s).
 \end{aligned}
\]
Regard $Q(s)$ as an operator on $(\R e_3)^\perp$, so
$I(s,n)=\langle Q(s)n,n\rangle$.
A zero moment would force $M$ to be a plane, so \eqref{eq:mono} gives
\[
 0<m(s)=\lambda_{\min}(Q(s))\le m(t)\qquad(s\le t).
\]
By Theorem~\ref{thm:models}, every sequence $s_j\to\infty$ has a
subsequence with $\N_1^{s_j}\to 2P$, where $P$ is spanned by $e_3$
and a horizontal unit vector $e$. By \eqref{eq:gausstail},
\[
 \begin{aligned}
 \frac{Q(s_j)}{s_j}
 &=\int_{\N_1^{s_j}}Y\otimes Y\,\rho_1\dd\mu\\
 &\longrightarrow 2\int_P\langle X,e\rangle^2\rho_1\dd\mu_P\,e\otimes e
 =4e\otimes e .
 \end{aligned}
\]
The limiting eigenvalues are independent of $P$. Hence
\begin{equation}\label{eq:eigs}
                    m(s)=o(s),\qquad \lambda_{\max}(Q(s))=(4+o(1))s.
\end{equation}

\Needspace{6\baselineskip}
\subsection{The heat equation on the two sheets}
Since \eqref{eq:center} uses the moment at twice the backward
time, we obtain compactness on half the given interval.

\startresult
\begin{lemma}[Limits of the normalized graphs]\label{lem:compact}
Let $S\to\infty$ along a sequence. Suppose the horizontal unit vectors
$n$ depend on $S$ and satisfy
\begin{equation}\label{eq:seq}
 \begin{gathered}
 0<B=I(S,n)=o(S),\\
 \frac{I(S\tau,n)}{B}\leq C\max(1,\tau^p)
 \quad(0<\tau<T)
 \end{gathered}
\end{equation}
for fixed $0<p<2$ and $1\le T\le\infty$. Choose a horizontal
unit vector $e\perp n$ and
use coordinates $(x,y,w)$ in the frame $(e,n,e_3)$ on $\N_\tau^S$.
Along a subsequence, the following statements hold.
\begin{enumerate}
\item The functions on the two ordered graphs
\[
 u_S^\pm(x,w,\tau)=\sqrt{S/B}\,v_S^\pm(x,w,\tau)
\]
converge locally smoothly on $\R^2\times(0,T/2)$ to ordered
functions $u^-\le u^+$. These functions are independent of $w$
and solve $u_\tau+u_{xx}=0$.
\item For $0<\tau<T/2$, the normalized Gaussian second moment satisfies
\begin{equation}\label{eq:limitmoment}
 \begin{gathered}
 \frac{I(S\tau,n)}{B}\longrightarrow
 \sum_\pm\int_{\R^2}|u^\pm|^2G_\tau\dd x\dd w,\\
 G_\tau(x,w)=\frac{e^{-(x^2+w^2)/(4\tau)}}{4\pi\tau}.
 \end{gathered}
\end{equation}
\item For $0<\tau<T/2$, the Gaussian integral of the product
of the first coordinate and the normalized second coordinate satisfies
\[
 \int_{\N_\tau^S}x\sqrt{S/B}\,y\rho_\tau\dd\mu
 \longrightarrow \sum_\pm\int_{\R^2}xu^\pm G_\tau\dd x\dd w .
\]
\item If $T=\infty$, the limits have the form $u^\pm=a_\pm+bx$
with $a_-\le a_+$. If also $p<1$, then $b=0$.
\end{enumerate}
\end{lemma}
\begin{proof}
Pass to a subsequence along which the frames converge and
$\N_\tau^S\to 2P$ for all $\tau>0$ by Theorem~\ref{thm:models}.
By \eqref{eq:gausstail} and \eqref{eq:seq},
\[
 2\int_P y^2\rho_1\dd\mu_P
 =\lim_{S\to\infty}\int_{\N_1^S} y^2\rho_1\dd\mu
 =\lim_{S\to\infty}\frac BS=0 .
\]
Thus $P=\{y=0\}$, and Corollary~\ref{cor:fixed} gives
$v_S^\pm\to0$ in $C^\infty_{\rm loc}(\R^2\times(0,\infty))$.
For either sign, write $u_S=u_S^\pm$ and $v_S=v_S^\pm$.
In the base variables $(x,w)$ the graphical flow equation gives
\[
 \begin{gathered}
 \partial_\tau u_S+a_S^{ij}\partial_{ij}u_S=0,\\
 a_S^{ij}=\delta_{ij}-\frac{\partial_i v_S\partial_j v_S}{1+|Dv_S|^2}.
 \end{gathered}
\]
On $\N_\tau^S$, set
\[
 U_S(X)=\frac{h_n(\sqrt S\,X)}{\sqrt B}=\sqrt{S/B}\,y .
\]
At $p=\sqrt S\,X$ we have $\rho_{S\tau}(p)=S^{-1}\rho_\tau(X)$.
Thus \eqref{eq:center} and \eqref{eq:seq} give, for $0<\tau<T/2$,
\begin{equation}\label{eq:scaledmoment}
 \begin{gathered}
 U_S^2\rho_\tau\le \frac{4\la(M)I(2S\tau,n)}{B}\rho_{3\tau},\\
 |U_S|^2\le C\max(1,\tau^p)e^{|X|^2/(6\tau)} .
 \end{gathered}
\end{equation}
Let $\Omega\Subset\Omega'\Subset\R^2\times(0,T/2)$ be
bounded space-time cylinders. On $\Omega'$ the matrices $a_S$
converge smoothly to the identity. Thus for large $S$,
\[
 \tfrac12\mathrm{Id}\le (a_S^{ij})\le\mathrm{Id},\qquad
 \|(a_S^{ij})\|_{C^k(\Omega')}\le C_k\quad(k\ge0).
\]
Equation \eqref{eq:scaledmoment} bounds
$u_S(x,w,\tau)=U_S(x,v_S(x,w,\tau),w)$ uniformly. In forward time
$t=-\tau$, spatial differentiation gives
\[
 (\partial_t-a_S^{ij}\partial_{ij})D^\beta u_S
 =\sum_{0<\gamma\le\beta}\binom{\beta}{\gamma}
 (D^\gamma a_S^{ij})D^{\beta-\gamma}\partial_{ij}u_S.
\]
The right-hand side has derivatives of $u_S$ of order at most
$|\beta|+1$. The interior Schauder estimate~\cite{Lieberman} on nested
cylinders, starting with the homogeneous equation, gives
\[
  \|u_S^\pm\|_{C^k(\Omega)}
  \le C_{k,\Omega,\Omega'}\|u_S^\pm\|_{C^0(\Omega')}
  \le C'_{k,\Omega,\Omega'}\qquad(k\ge0).
\]
A diagonal subsequence converges locally smoothly to $u^-\le u^+$.

The translation $\N_{\tau+\sigma}^S=\N_\tau^S-\sqrt S\,\sigma e_3$
preserves the order in $y$. Near each interior graph point and
for sufficiently small $|\sigma|$,
\[
 u_S^\pm(x,w,\tau+\sigma)=u_S^\pm(x,w+\sqrt S\,\sigma,\tau).
\]
Differentiation at $\sigma=0$ gives
\begin{equation}\label{eq:transport}
             \partial_\tau u_S^\pm=\sqrt S\,\partial_w u_S^\pm .
\end{equation}
It follows that $\partial_w u_S^\pm=S^{-1/2}\partial_\tau u_S^\pm
\to0$ locally uniformly. Each limit $u=u^\pm$ therefore satisfies
$u_w=0$ and $u_\tau+u_{xx}=0$. At $w=0$, \eqref{eq:scaledmoment}
and $v_S^\pm\to0$ give
\[
 |u(x,\tau)|\le C(1+\tau^{p/2})e^{x^2/(12\tau)} .
\]
To pass to the full moments, fix $0<\tau<T/2$. By
\eqref{eq:scaledmoment} and $2|xU_S|\le x^2+U_S^2$,
\[
 \begin{aligned}
 &\int_{\N_\tau^S\setminus B_L}(U_S^2+|xU_S|+x^2)\rho_\tau\dd\mu\\
 &\qquad\le C_\tau\int_{\N_\tau^S\setminus B_L}
       (\rho_{3\tau}+x^2\rho_\tau)\dd\mu
 \longrightarrow0
 \end{aligned}
\]
as $L\to\infty$, uniformly in $S$ by \eqref{eq:gausstail}.
For $\zeta\in C_c(\R^3)$ and $\mathcal P(x,u)=u^2$, $xu$ or $x^2$,
the two-sheet convergence of Corollary~\ref{cor:fixed} on
$\supp\zeta$ and $\sqrt{1+|Dv_S^\pm|^2}\to1$ give
\[
 \int_{\N_\tau^S}\zeta \mathcal P(x,U_S)\rho_\tau\dd\mu
 \longrightarrow\sum_\pm\int_{\R^2}
 \zeta(x,0,w)\mathcal P(x,u^\pm)G_\tau\dd x\dd w .
\]
The estimate
\[
 |u^\pm|^2 G_\tau\le C_\tau e^{-x^2/(12\tau)-w^2/(4\tau)}
\]
and $2|xu^\pm|\le x^2+|u^\pm|^2$ also control the limiting tails.
Thus we may remove the cutoff. Taking $\mathcal P=u^2$ and $\mathcal P=xu$
proves (ii) and (iii), since
$\int_{\N_\tau^S}U_S^2\rho_\tau\dd\mu=I(S\tau,n)/B$.
By linearity the same limit formula holds for $\mathcal P=(u-dx)^2$ with
any fixed $d\in\R$.

We record two heat identities valid also on finite intervals. Write
\[
 \begin{aligned}
 g_\tau(x)&=(4\pi\tau)^{-1/2}e^{-x^2/(4\tau)},\\
 \langle v\rangle_\tau&=\int_\R v(x,\tau)g_\tau(x)\dd x .
 \end{aligned}
\]
For $u=u^\pm$ and $k\ge0$ put $v=\partial_x^k u$ and
$\mathcal E_k(\tau)=\langle v^2\rangle_\tau$. Since $v_\tau=-v_{xx}$ and
$\partial_\tau g_\tau=\partial_{xx}g_\tau$, we have
\begin{equation}\label{eq:heat}
 \begin{aligned}
 \frac{d}{d\tau}\langle v\rangle_\tau&=0,\\
 \mathcal E_k'(\tau)&=\langle (v^2)_{xx}-2vv_{xx}\rangle_\tau
           =2\mathcal E_{k+1}(\tau).
 \end{aligned}
\end{equation}
Indeed, on a compact interval $[a,b]\subset(0,T/2)$ choose
$\sigma>0$ with $b+\sigma<T/2$. Put $r=\min(1/2,\sqrt\sigma/2)$.
Interior heat estimates~\cite{Lieberman} on the backward-time cylinders
$B_r(x)\times[\tau,\tau+r^2]$ give
\[
 |\partial_x^k u(x,\tau)|
 \le C_{a,b,k,\sigma}\exp\bigl((|x|+1)^2/(12\tau)\bigr).
\]
For $a\le\tau\le b$ we have
\[
 g_\tau(x)\exp\bigl((|x|+1)^2/(6\tau)\bigr)
 \le C_a e^{-x^2/(24b)} .
\]
Since $\partial_\tau\partial_x^k u=-\partial_x^{k+2}u$, this bound
justifies differentiation and integration by parts in \eqref{eq:heat}.

If $T=\infty$, then $\mathcal E_0(\sigma)\le C\max(1,\sigma^p)$ by
\eqref{eq:limitmoment}. Each $\mathcal E_k$ is nondecreasing. For
$\sigma>\tau>0$, integrating \eqref{eq:heat} twice gives
\[
 \mathcal E_0(\sigma)\ge 2(\sigma-\tau)\mathcal E_1(\tau)
 +2(\sigma-\tau)^2\mathcal E_2(\tau).
\]
Letting $\sigma\to\infty$ shows that $\mathcal E_2(\tau)=0$ and, if $p<1$,
also $\mathcal E_1(\tau)=0$. Thus $u_{xx}=u_\tau=0$. The affine limits
have the same slope since they are ordered on the whole line.
\end{proof}

\subsection{The Gaussian mean on each sheet}
Set $\tau_0=1/20$. Although both sheets belong to a single end,
we can follow their means separately in the frame of
Lemma~\ref{lem:compact}.

\startresult
\begin{lemma}\label{lem:sheetmeans}
Suppose $B=I(S,n)\to\infty$ and $B/S\to0$.
For every pair of limits in Lemma~\ref{lem:compact} with $T=1$,
\[
      \langle u^-\rangle_\tau=\langle u^+\rangle_\tau=0
                  \qquad(0<\tau\le\tau_0).
\]
In particular, $u^-=u^+$ on $\R\times(0,\tau_0]$.
\end{lemma}
\begin{proof}
Monotonicity gives $I(s,n)\le B$ for $s\le S$, so \eqref{eq:seq}
holds with $T=1$. Fix a subsequence giving the stated limits.
For $s>B$ put
\[
 \begin{gathered}
 \ell=s/B,\qquad L_s=c\sqrt{\log\ell},\qquad c=10^{-3},\\
 \chi_s(X)=\chi\bigl(X/(\sqrt s\,L_s)\bigr),
 \end{gathered}
\]
where $\chi\in C_c^\infty(B_1(0))$ is radial on $\R^3$, takes
values in $[0,1]$ and equals one on $B_{1/2}(0)$. When there are
two ordered graphs in a neighborhood of the support on $M_{-s}$,
define
\begin{equation}\label{eq:sheetmeans}
 F_\pm(s)=B^{-1/2}\int_{\text{sheet }\pm}
                        \chi_s h_n\rho_s\dd\mu .
\end{equation}

Fix a large $A$, set $s=AB$ and $L=c\sqrt{\log A}$. Then
$s\to\infty$ and $s/S\to0$. From any subsequence, first extract one
with converging horizontal frames. By Theorem~\ref{thm:models} and
Corollary~\ref{cor:fixed}, pass further so that $\N_1^s\to2P$ smoothly.
Let $\theta=\angle(P,\{y=0\})\in[0,\pi/2]$. Since
$|\nabla_P y|=\sin\theta$ and the Gaussian variance along each
unit vector in $P$ is two, \eqref{eq:gausstail} gives
\[
  4\sin^2\theta=2\int_P y^2\rho_1\dd\mu_P
        =\lim_{S\to\infty}\frac{I(s,n)}s\le A^{-1}.
\]
Write $q=(x,w)$ and let $\Pi(x,y,w)=q$. The plane $P$ has equation
$y=\alpha x$ with $|\alpha|=\tan\theta\le C/\sqrt A$. Take $A$
large enough that $L\ge5$ and $2CL/\sqrt A<1/4$.
For $|q|\le2L$, smooth convergence gives two normal graphs over $P$
with a fixed unit normal $\nu_P$,
\[
 \begin{gathered}
 X_\pm(q)=(x,\alpha x,w)+f_\pm(q)\nu_P,\\
 \Pi X_\pm(q)=q+f_\pm(q)\Pi\nu_P .
 \end{gathered}
\]
Here $\|f_\pm\|_{C^1}\to0$ for fixed $A$. For $|q'|\le3L/2$ and
large $S$, the map $T_\pm(q)=q'-f_\pm(q)\Pi\nu_P$ satisfies
\[
 \sup_{|q|\le2L}|T_\pm(q)|\le 3L/2+\|f_\pm\|_\infty<2L,\qquad
 \|DT_\pm\|_\infty<1/2 .
\]
Its unique fixed point solves $\Pi X_\pm(q)=q'$, so each sheet
projects diffeomorphically over the smaller disk. Smooth convergence
excludes other points in $B_L$. Rescaling \eqref{eq:sheetmeans} gives
\[
 F_\pm(AB)\longrightarrow\sqrt A\int_P\chi(X/L)y\rho_1\dd\mu_P=0
\]
by oddness. Since every subsequence admits such a further subsequence,
both means exist for large $S$ and tend to zero for each fixed large $A$.

Take $A_j\to\infty$. Passing to a further subsequence $S_j$ with
$B_j=I(S_j,n_j)$, we can arrange that
\[
 A_j B_j/S_j<1/j,\qquad
 |F_-(A_jB_j)|+|F_+(A_jB_j)|<1/j .
\]
Suppress $j$ and keep $B$ and the frame fixed as $s$ ranges over
$[s_0,s_1]=[AB,\tau_0 S]$. For any sequence of such $s$, $\ell=s/B\ge A\to\infty$ and
\[
 \int_{\N_1^s}y^2\rho_1\dd\mu=\frac{I(s,n)}s\le \ell^{-1}\to0 .
\]
Thus every subsequential limit in Theorem~\ref{thm:models}
is $2\{y=0\}$ at all positive backward times. The subsequence criterion
gives convergence of area measures locally uniformly on compact
subintervals of $\tau>0$ along any such sequence of $s$.

Take $R=\sqrt s$ and $K=L_s$ in Proposition~\ref{prop:strip}.
For $(x,y,z)\in\Sigma_R$ in the box of \eqref{eq:strip}, put
$\sigma=z/R$. Since $1/8<\sigma<5$ and $2s\sigma\le10\tau_0 S<S$,
\eqref{eq:center} at the point $R(x,y,0)\in M_{-s\sigma}$ gives
\begin{equation}\label{eq:log}
 |y|^2\le C\frac{I(2s\sigma,n)}s e^{(x^2+y^2)/(6\sigma)}
       \le C\ell^{-1}e^{(400/3)L_s^2}\le C\ell^{-4/5}.
\end{equation}
Here $|x|<10L_s$, $|y|<3$ and $(400/3)c^2<1/5$. With
$\eps=C\ell^{-2/5}$ we have
\[
 K\eps\to0,\qquad K/R=c\sqrt{\log\ell/(B\ell)}\to0 .
\]
Proposition~\ref{prop:strip}
gives two graphs at time one over $|q|\le2L_s$ in $|y|<1$.
Moreover, on $\N_1^s\cap B_{3L_s/2}$, \eqref{eq:center} gives
$|y|^2\le C\ell^{-1}e^{|X|^2/6}=o(1)$, so these graphs contain every such $X$. If either conclusion failed for infinitely many
$j$, select $s_j\in[s_0,s_1]$ at the failures. The preceding estimates
give the hypotheses of Proposition~\ref{prop:strip} along that
sequence, a contradiction. Thus both conclusions hold uniformly
throughout $[s_0,s_1]$ for all large $j$.

Put $r_s=\sqrt s L_s$. In the original coordinates the two heights are
\[
 \begin{gathered}
 b_\pm(q,s)=\sqrt s\,v_s^\pm(q/\sqrt s,1)\qquad(|q|<2r_s),\\
 -\sqrt s<b_-(q,s)<b_+(q,s)<\sqrt s .
 \end{gathered}
\]
At both points the spatial Jacobian of $\Pi$ is $|\nu_y|>0$.
Thus $(X,s)\mapsto(\Pi X,s)$ on the translated flow has two
smooth local inverses near $(q,s)$. Their heights remain ordered
and in $(-\sqrt s,\sqrt s)$, where each fiber has exactly two points.
Hence the local heights agree with $b_\pm$ on overlaps. At the endpoints we use
one-sided intervals. The graphs contain $M_{-s}\cap B_{3r_s/2}$,
while $\supp\chi_s\subset B_{r_s}$. Thus $\chi_s h_n$ on either
sheet extends smoothly by zero to the rest of the flow.

Set $D_s=D_{0,s}$, $\dd\gamma_s=\rho_s\dd\mu_{M_{-s}}$ and $h=h_n$.
Apply \eqref{eq:huisken} to the smooth extension from each sheet,
using \eqref{eq:ambient} and $(\partial_t-\Delta)h=0$:
\begin{equation}\label{eq:cutvariation}
 \begin{aligned}
 \sqrt B\,F_\pm'(s)
  &=\int_{\text{sheet }\pm}\chi_s h |D_s|^2\dd\gamma_s\\
  &\quad+\int_{\text{sheet }\pm} h\bigl(\partial_s^{\,a}\chi_s+
                 \tr_{TM_{-s}}D^2\chi_s\bigr)\dd\gamma_s\\
  &\quad+2\int_{\text{sheet }\pm}\langle\nabla\chi_s,\nabla h\rangle\dd\gamma_s .
 \end{aligned}
\end{equation}
Bound the absolute value of each sheet integral by the integral of
the absolute value over the whole slice. With
$I_0(s)=\int_{M_{-s}}\dd\gamma_s$, \eqref{eq:huisken} and
\eqref{eq:mono} give
\begin{equation}\label{eq:budget}
 \begin{aligned}
 \int_{s_0}^{s_1}\!\!\int |D_s|^2\dd\gamma_s\dd s
     &= I_0(s_1)-I_0(s_0)\le 2-I_0(s_0),\\
 \int_{s_0}^{s_1}\!\!\int
     \bigl(h^2|D_s|^2+2|\nabla h|^2\bigr)\dd\gamma_s\dd s
     &= I(s_1,n)-I(s_0,n)\le B .
 \end{aligned}
\end{equation}
Write $\dd\gamma=\dd\gamma_s\dd s$ on the whole flow for $s_0\le s\le s_1$.
For the first term of \eqref{eq:cutvariation}, Cauchy--Schwarz gives
\[
 \frac1{\sqrt B}\int |h|\,|D_s|^2\dd\gamma
 \le\left(\frac1B\int h^2|D_s|^2\dd\gamma\right)^{1/2}
    \left(\int|D_s|^2\dd\gamma\right)^{1/2}
 \le\sqrt{2-I_0(s_0)} .
\]

The derivatives of $\chi_s$ are supported in
$E_s=\{|X|\ge r_s/2\}$. By \eqref{eq:gausstail},
$\gamma_s(E_s)\le Ce^{-L_s^2/64}=C\ell^{-\beta}$ with $\beta=c^2/64$.
Since $sr_s'/r_s=1/2+1/(2\log\ell)$ and $L_s\ge5$,
\[
 |D\chi_s|\le C/\sqrt s,\qquad
 |\partial_s^{\,a}\chi_s|+|D^2\chi_s|\le C/s .
\]
For the second term we use
$\int_{E_s}|h|\dd\gamma_s\le\sqrt{I(s,n)\gamma_s(E_s)}$.
For the last term we use $2\int|\nabla h|^2\dd\gamma\le B$
from \eqref{eq:budget}. Thus
\[
 \begin{aligned}
 \frac1{\sqrt B}\int_{s_0}^{s_1}\int_{E_s}|h|\dd\gamma_s\frac{\dd s}{s}
 &\le C\int_A^\infty\ell^{-\beta/2}\frac{\dd\ell}{\ell}
 \le CA^{-\beta/2},\\
 \frac{2}{\sqrt B}\int|\nabla\chi_s|\,|\nabla h|\dd\gamma
 &\le\left(2\int|D\chi_s|^2\dd\gamma\right)^{1/2}
 \le C\left(\int_A^\infty\ell^{-\beta}\frac{\dd\ell}{\ell}\right)^{1/2}
 \le CA^{-\beta/2}.
 \end{aligned}
\]
Combining the three estimates gives
\[
 \sup_{s_0\le s\le s_1}|F_\pm(s)-F_\pm(s_0)|
       \le \sqrt{2-I_0(s_0)}+C A^{-\beta/2}\longrightarrow0
\]
by Lemma~\ref{lem:ends}.

Fix $0<\tau\le\tau_0$. Eventually $s_0<S\tau\le s_1$, and
$L_{S\tau}\to\infty$. On each fixed compact set in the base,
$\N_\tau^S=\sqrt\tau\,\N_1^{S\tau}$ and the order in $y$ give
\[
 \frac{b_\pm(\sqrt S\,q,S\tau)}{\sqrt B}
   =\sqrt{\frac{S\tau}{B}}\,v_{S\tau}^\pm(q/\sqrt\tau,1)
   =u_S^\pm(q,\tau).
\]
Also $\chi_{S\tau}(\sqrt S\,X)=\chi(X/(\sqrt\tau L_{S\tau}))\to1$
locally uniformly.
By \eqref{eq:scaledmoment}, \eqref{eq:gausstail}
and $2|U_S|\le1+U_S^2$, the tails of $|U_S|\rho_\tau$ are uniformly
small. Passing to the limit in \eqref{eq:sheetmeans} gives
\[
 0=\lim F_\pm(S\tau)=
   \int_{\R^2}u^\pm(x,\tau)G_\tau(x,w)\dd x\dd w
   =\langle u^\pm\rangle_\tau .
\]
The continuous nonnegative difference $u^+-u^-$ has integral
zero against a strictly positive density, so it vanishes.
\end{proof}

\subsection{Choosing a fixed direction}

\startresult
\begin{proposition}[Uniform Gaussian second moment bound]\label{prop:bounded}
\leavevmode
\begin{enumerate}
\item $\sup_{s\ge1}m(s)<\infty$.
\item There is a horizontal unit vector $n_\infty$, unique up to
sign, for which
\[
     \sup_{s\ge1}J(s)<\infty,\qquad J(s)=I(s,n_\infty).
\]
\end{enumerate}
\end{proposition}
\begin{proof}
Suppose $m$ is unbounded. By \eqref{eq:mono} and polarization,
$Q(s)$ is continuous. Choose $S=S_j\in[1,j]$ so that
\[
 \frac{m(S)}S=\min_{1\le s\le j}\frac{m(s)}s\longrightarrow0
\]
by \eqref{eq:eigs}. Since $m(s)/s$ is continuous and positive,
$S\to\infty$. Set $n=n_S$, $B=m(S)$ and choose a horizontal unit
vector $e\perp n$. Then $B\to\infty$ by monotonicity. For
$1\le S\tau\le S$, we have $m(S\tau)/(S\tau)\ge B/S$, whence
\begin{equation}\label{eq:pick}
     \tau B\le m(S\tau)\le I(S\tau,n)\le B
            \qquad(1/S\le\tau\le1).
\end{equation}
The upper bound holds also for $0<\tau<1/S$.
By Lemmas~\ref{lem:compact} and \ref{lem:sheetmeans} with $T=1$,
along a subsequence we have for $0<\tau\le\tau_0$
\[
  u^-=u^+=u,\qquad \langle u\rangle_\tau=0,\qquad
  \langle u_x\rangle_\tau=\langle u_x\rangle_{\tau_0}=:d,
\]
where the last equality follows from \eqref{eq:heat}.

For smooth $v$ with $v,v'$ square integrable against $g_\tau$,
we use the Gaussian Poincar\'e inequality
\[
 \langle(v-\langle v\rangle_\tau)^2\rangle_\tau
 \le\langle(v-v(0))^2\rangle_\tau
 \le 2\tau\langle (v')^2\rangle_\tau .
\]
The first inequality follows by minimizing over constants.
For $x>0$, Cauchy--Schwarz followed by integration gives
\[
 \begin{aligned}
 \int_0^\infty (v(x)-v(0))^2g_\tau(x)\dd x
 &\le\int_0^\infty |v'(\xi)|^2\int_\xi^\infty xg_\tau(x)\dd x\dd\xi\\
 &=2\tau\int_0^\infty |v'|^2g_\tau\dd x .
 \end{aligned}
\]
Reflection gives the estimate on the negative half-line.

Applying this to the mean-zero functions $u-dx$ and $u_x-d$
and using monotonicity of $\mathcal E_2$ in \eqref{eq:heat}, we obtain
\begin{equation}\label{eq:quadratic}
 \langle (u-dx)^2\rangle_\tau
 \le 2\tau\langle (u_x-d)^2\rangle_\tau
 \le 4\tau^2 \mathcal E_2(\tau_0).
\end{equation}
To cancel the linear term, rotate $n$ in the horizontal plane. For $X\in\N_\tau^S$,
\[
 \begin{aligned}
 \widehat n&=\frac{n-d\sqrt{B/S}\,e}{\sqrt{1+d^2 B/S}},\\
 \sqrt{S/B}\,\langle X,\widehat n\rangle
     &=\frac{U_S(X)-dx}{\sqrt{1+d^2B/S}} .
 \end{aligned}
\]
Fix $0<\tau\le\tau_0$. Once $S\tau\ge1$, \eqref{eq:pick} and
Lemma~\ref{lem:compact} give
\[
 \begin{aligned}
 \tau&\le\frac{m(S\tau)}B\le\frac{I(S\tau,\widehat n)}B\\
 &=\frac{\displaystyle\int_{\N_\tau^S}(U_S-dx)^2\rho_\tau\dd\mu}
          {1+d^2B/S}
 \longrightarrow 2\langle (u-dx)^2\rangle_\tau .
 \end{aligned}
\]
The same subsequence works for every $0<\tau\le\tau_0$.
By \eqref{eq:quadratic}, $1\le8\tau\mathcal E_2(\tau_0)$, impossible
as $\tau\downarrow0$. Thus $m$ is bounded.

Choose $s_j\to\infty$ with $n_{s_j}\to n_\infty$.
For fixed $t\ge1$ and $s_j\ge t$,
\[
 I(t,n_{s_j})\le I(s_j,n_{s_j})=m(s_j)\le\sup_{s\ge1}m(s)<\infty .
\]
Passing to the limit bounds $J(t)$ uniformly. For independent
horizontal unit vectors $n_1,n_2$, the inequality
$|Y|^2\le C(h_{n_1}^2+h_{n_2}^2)$ gives
$\tr Q(s)\le C(I(s,n_1)+I(s,n_2))$. By \eqref{eq:eigs} the trace
tends to infinity, proving uniqueness up to sign.
\end{proof}

\Needspace{6\baselineskip}
\begin{corollary}[Convergence of the minimizing directions]\label{prop:slow}
Choose the sign of $n_s$ so that \mbox{$\langle n_s,n_\infty\rangle\ge0$}.
Then the following hold.
\begin{enumerate}
\item $|n_s-n_\infty|=O(s^{-1/2})$.
\item For any horizontal unit vector $v$,
\begin{equation}\label{eq:slow}
   \lim_{s\to\infty}\frac{I(s,v)}s
        =4\bigl(1-\langle v,n_\infty\rangle^2\bigr).
\end{equation}
\end{enumerate}
\end{corollary}
\begin{proof}
In the orthonormal eigenbasis of $Q(s)$,
\[
 I(s,v)=m(s)+\bigl(\lambda_{\max}(Q(s))-m(s)\bigr)
                   (1-\langle v,n_s\rangle^2).
\]
Taking $v=n_\infty$ and using \eqref{eq:eigs} gives, for large $s$,
\[
 |n_s-n_\infty|^2\le
 2(1-\langle n_s,n_\infty\rangle^2)
   =\frac{2(J(s)-m(s))}{\lambda_{\max}(Q(s))-m(s)}
   \le C/s .
\]
Dividing the eigenbasis identity by $s$ now proves \eqref{eq:slow}.
\end{proof}

\section{Slab rigidity and convergence to the boundary planes}\label{sec:means}
In this section choose a horizontal unit vector $e\perp n_\infty$,
where $n_\infty$ is given by Proposition~\ref{prop:bounded}, and use the
orthonormal frame $(e,n_\infty,e_3)$. Set $x=\langle X,e\rangle$,
$y=h_{n_\infty}$, $a=\inf_M y$ and $b=\sup_M y$.

\subsection{The two atoms in the original scale}

\begin{proof}[Proof of Theorem~\ref{thm:width}]
By Proposition~\ref{prop:bounded} the direction $n_\infty$ is unique
up to sign and $0<J_\infty=\lim_{s\to\infty}J(s)<\infty$.
Applying \eqref{eq:globalmoment} to the signed height $h=y$ gives
$\sup_M y^2\le J_\infty$. Since $\sys y=0$,
attainment of either extreme would force $M$ to be a plane by the strong
maximum principle~\cite{GT}, contrary to $\la(M)=2$. Thus $a<y<b$.

For any subsequential limit $2P$ of $\N_1^S$ in Theorem~\ref{thm:models},
\eqref{eq:gausstail} and \eqref{eq:slow} yield
\[
 2\int_P y^2\rho_1\dd\mu_P=\lim_{S\to\infty}S^{-1}J(S)=0 .
\]
Thus $P=\{y=0\}$. Corollary~\ref{cor:fixed} upgrades convergence
of the full family to smooth local convergence with multiplicity two.

Take any sequence $S\to\infty$. For $S\ge1$,
\[
 0<J(1)\le J(S)\le J_\infty,\qquad
 \frac{J(S\tau)}{J(S)}\le \frac{J_\infty}{J(1)}\quad(\tau>0).
\]
Apply Lemma~\ref{lem:compact} with $n=n_\infty$, $p=1/2$,
$T=\infty$ and $B=J(S)$. Since $J(S)\to J_\infty$, along a
subsequence the functions
\[
 f_S^\pm(x,w,\tau)=\sqrt S\,v_S^\pm(x,w,\tau)
               =\sqrt{J(S)}\,u_S^\pm(x,w,\tau)
\]
converge locally smoothly to constants $a\le d_-\le d_+\le b$.
For any fixed center $p\in\R^3$ and
$\varphi\in C([a,b])$ we have
\[
 \begin{aligned}
 \int_{M_{-S}}\varphi(y)\rho_{p,S}\dd\mu
 &=\int_{\N_1^S}\varphi(\sqrt S\,y)\rho_{p/\sqrt S,1}\dd\mu\\
 &\longrightarrow\varphi(d_-)+\varphi(d_+).
 \end{aligned}
\]
This follows from local smooth convergence and \eqref{eq:gausstail},
since $\varphi$ is bounded and $p/\sqrt S\to0$.

Take $\varphi(r)=\dist(r,[d_-,d_+])$. This convex function grows at
most linearly. For $p\in M$, \eqref{eq:convex} at $t=0$ and the
preceding limit give
\[
 0\le\varphi(y(p))\le\varphi(d_-)+\varphi(d_+)=0.
\]
Thus $y(M)\subset[d_-,d_+]$, so $d_-=a$ and $d_+=b$. Every
sequence has a subsequence with these same ordered limits. Hence
\begin{equation}\label{eq:originalgraphs}
       f_S^-\to a,\qquad f_S^+\to b
      \quad\text{in } C^\infty_{\rm loc}(\R^2\times(0,\infty)).
\end{equation}
Taking $p=0$ in the integral limit for arbitrary
$\varphi\in C([a,b])$ proves \eqref{eq:atoms}.
\end{proof}

\Needspace{7\baselineskip}
\subsection{Exponential convergence in a cone}

\startresult
\begin{proposition}[Convergence in a cone]\label{prop:cone}
Under the hypotheses of Theorem~\ref{thm:width}, there are
$\kappa\in(0,1)$ and $Z>0$ with the following properties.
\begin{enumerate}
\item Over the cone $\{z\ge Z,\ |x|\le\kappa z\}$, the surface consists of two smooth graphs $y=y^-(x,z)<y^+(x,z)$.
\item Write $d_-=a$, $d_+=b$. For each integer $j\ge0$ there is $C_j$
such that
\begin{equation}\label{eq:conerate}
 |D^j(y^\pm-d_\pm)(x,z)|\le C_j e^{-\kappa^2 z/16}
            \qquad(z\ge 2Z,\ |x|\le\kappa z/8).
\end{equation}
Here $D$ denotes differentiation in $(x,z)$.
\end{enumerate}
\end{proposition}
\begin{proof}
Put $C_0=1+\max(|a|,|b|)$. Consider a sequence of base points
$(x_j,z_j)$ with $z_j\to\infty$ and $|x_j|/z_j\to0$. Use
Proposition~\ref{prop:strip} with
\[
 R_j=\sqrt{z_j},\qquad K_j=\max(5,|x_j|/R_j),\qquad
 \eps_j=C_0/R_j .
\]
The slab gives \eqref{eq:strip} with $K_j/R_j\to0$ and
$K_j\eps_j\to0$. The proof of Theorem~\ref{thm:width} gives
measure convergence. At $\tau=1$ all preimages of $(x_j/R_j,0)$
lie in $|y|\le\eps_j<1$, so there are exactly two. At the
corresponding points the estimates in Proposition~\ref{prop:strip}
scale back to
\[
 |Dy^\pm|=|Dv_{z_j}^\pm|\le C\sqrt{\eps_j},\qquad
 |D^2y^\pm|=R_j^{-1}|D^2v_{z_j}^\pm|\le C/R_j .
\]
For some $Z,\kappa>0$, every base point with $z\ge Z$ and
$|x|\le\kappa z$ has exactly two regular preimages with
$|Dy^\pm|,|D^2y^\pm|\le1$. Otherwise there are points $(x_j,z_j)$
with $z_j\ge j$ and $|x_j|\le z_j/j$ where this property fails,
contradicting the estimates above. Ordering by $y$ identifies the
graphs on overlaps. Decrease $\kappa$ and increase $Z$ so that
the same property holds in a neighborhood of the closed cone.

For $T>Z$ consider the portion of either graph with $Z\le z\le T$.
Set
\[
 V=e^{-\kappa^2 z/8}\cosh(\kappa x/4),\qquad
 P_T=3-\frac2T\left(z-\frac{x^2}{2}\right).
\]
As an average of exponentials of linear functions, $V$ is convex.
Since $\sys f=\tr_{TM}D^2 f+\partial_z f$ by \eqref{eq:identities},
\[
 \begin{gathered}
 \sys V\le(\kappa^2/16+\kappa^4/64-\kappa^2/8)V\le0,\\
 \sys P_T=\frac{2|\nabla x|^2-2}{T}=-\frac{2\langle\nu,e\rangle^2}{T}\le0 .
 \end{gathered}
\]
Since $z\le T$, $P_T\ge1$ on the truncated cone. On the bottom and
sides, respectively,
\[
 V(x,Z)\ge e^{-\kappa^2 Z/8},\qquad
 V(\pm\kappa z,z)\ge\tfrac12e^{\kappa^2 z/8}\ge\tfrac12.
\]
Choose $C$ independent of $T$ with $CV\ge2C_0$ on these edges.
For $\eta>0$, choose $L$ with $\eta L^2\ge2C_0$. On the top edge,
\[
 \eta P_T(x,T)=\eta(1+x^2/T)\ge2C_0
 \qquad(|x|\ge L\sqrt T).
\]
On the remaining part,
\[
   y^\pm(x,T)=f_T^\pm(x/\sqrt T,0,1)\longrightarrow d_\pm
       \quad\text{uniformly for } |x|\le L\sqrt T
\]
by \eqref{eq:originalgraphs}. For all sufficiently large $T$,
$|y^\pm-d_\pm|\le\eta\le\eta P_T$ there. Apply the maximum
principle to both signs of $y-d_\pm$ on the corresponding graph,
using $\sys y=0$. This gives
\[
                    |y^\pm-d_\pm|\le CV+\eta P_T .
\]
For fixed $(x,z)$ let $T\to\infty$ and then $\eta\downarrow0$.
Since $P_T\to3$, we obtain
\[
  |y^\pm-d_\pm|\le C e^{-\kappa^2 z/8+\kappa|x|/4}
            \le C e^{-\kappa^2 z/16}
                  \qquad (|x|\le\kappa z/4).
\]

Finally, put $v=y^\pm-d_\pm$ and take a unit disk in the base centered
at a point with $|x|\le\kappa z/8$ and $z\ge2Z$. After increasing
$Z$, the entire disk lies in the preceding smaller cone. Since
$Dv=Dy^\pm$, the graph equation is
\[
 a^{ij}v_{ij}+v_z=0,\qquad
 a^{ij}=\delta_{ij}-\frac{v_i v_j}{1+|Dv|^2}.
\]
The first two derivative bounds give
\[
 \tfrac12\mathrm{Id}\le(a^{ij})\le\mathrm{Id},\qquad |Da^{ij}|\le C .
\]
On the concentric disk of radius $1/2$, interior Schauder
estimates~\cite{GT} give $\|v\|_{C^{2,\alpha}}\le C\|v\|_{L^\infty(B_1)}$,
so $a^{ij}$ is
uniformly $C^{1,\alpha}$ there. Iteration on nested disks gives
\[
 |D^jv(x,z)|\le C_j\|v\|_{L^\infty(B_1(x,z))}
             \le C'_j e^{-\kappa^2 z/16}.
\]
\end{proof}

\subsection{Gaussian averages of the two graphs}

Let $c=10^{-3}$, $L_S=c\sqrt{\log S}$ and
$\psi\in C_c^\infty(B_1(0))$ on $\R^2$, with $0\le\psi\le1$ and
$\psi=1$ on $B_{1/2}(0)$. With $q=(x,w)$ and $G_1(q)=G_1(x,w)$, define
\[
      \bar f^\pm(S)=\int_{\R^2}\psi(q/L_S)f_S^\pm(q,1)G_1(q)\dd q ,
\]
extending the integrand by zero off the support of the cutoff.

\startresult
\begin{lemma}[Convergence of the Gaussian means]\label{lem:averages}
For $d_-=a$, $d_+=b$ and all sufficiently large $S$,
\begin{equation}\label{eq:summable}
 |\bar f^\pm(S)-d_\pm|+S|(\bar f^\pm)'(S)|\le CS^{-c^2/16}.
\end{equation}
\end{lemma}
\begin{proof}
For $|q|\le 2L_S$ and $S$ large, the point
$(\sqrt S x,S+\sqrt S w)$ lies in the cone of \eqref{eq:conerate}.
The ordering of the two graphs gives
$f_S^\pm(q,1)=y^\pm(\sqrt S x,S+\sqrt S w)$. The chain rule then gives
\[
 S\partial_S f_S^\pm(q,1)
 =\tfrac12\sqrt S x\,\partial_x y^\pm
    +(S+\tfrac12\sqrt S w)\partial_z y^\pm .
\]
Thus, on this region,
$|f_S^\pm-d_\pm|+S|\partial_S f_S^\pm|\le Ce^{-\sigma S}$
for some $\sigma>0$.
Since $SL_S'/L_S=1/(2\log S)$,
\[
 |S\partial_S\psi(q/L_S)|+|1-\psi(q/L_S)|
 \le C\mathbf 1_{\{|q|\ge L_S/2\}} .
\]
Differentiating on the locally uniform compact support gives
\[
 \begin{aligned}
 |\bar f^\pm(S)-d_\pm|+S|(\bar f^\pm)'(S)|
 &\le C e^{-\sigma S}+C\int_{|q|\ge L_S/2}G_1(q)\dd q\\
 &= C e^{-\sigma S}+C e^{-L_S^2/16}.
 \end{aligned}
\]
This proves \eqref{eq:summable}.
\end{proof}

\Needspace{9\baselineskip}
\section{Slab width and classification}\label{sec:finish}

\startresult
\begin{corollary}[The width of the slab]\label{cor:width}
Let $a,b,n$ be as in Theorem~\ref{thm:width}.
\begin{enumerate}
\item For any $d\in\R$,
\[
 \lim_{R\to\infty}
 R^2\int_{\N_1^{R^2}}\left(h_n-\frac dR\right)^2\rho_1\dd\mu
       =(a-d)^2+(b-d)^2 .
\]
\item The slab width $W=b-a$ satisfies
\begin{equation}\label{eq:width}
 W^2=2\min_{d\in\R}\lim_{s\to\infty}
                 \int_{M_{-s}}(h_n-d)^2\rho_s\dd\mu .
\end{equation}
\end{enumerate}
\end{corollary}
\begin{proof}
With $s=R^2$, rescaling the integral in (ii) gives the expression
in (i). Testing \eqref{eq:atoms} with $(t-d)^2$ gives their common limit
\[
 (a-d)^2+(b-d)^2=2\left(d-\tfrac{a+b}{2}\right)^2+\tfrac12 W^2 .
\]
Minimizing over $d$ proves \eqref{eq:width}.
\end{proof}

\startresult
\begin{proof}[Proof of Theorem~\ref{thm:main}]
For $g(M)<\infty$ and $\la(M)<3$, Corollary~\ref{cor:multi}
gives a unique end $E$. By Lemma~\ref{lem:ends} and Theorem~\ref{thm:models},
\[
 \la_E=\la(M)\in\{1,\sqrt{2\pi/e},2\}.
\]

If $\la_E=1$, unit density and monotonicity give
$F_{p,s}(M-se_3)=1$ for $p\in M$ and $s>0$. Equality in
\eqref{eq:huisken} gives $D_{p,s}=0$, or in the original coordinates,
\[
 (X-p)^\perp+s e_3^\perp=0\qquad(X\in M,\ s>0).
\]
Subtracting at two scales gives $e_3^\perp=0$. Thus $M$ is a
vertical plane by Section~\ref{subsec:geometry}.

If $\la_E=\sqrt{2\pi/e}$, let $\mathcal K=\overline{M\setminus E}$. For
$0<a\le\tau\le b$,
\[
 \inf_{X\in\mathcal K}R^{-1}|X-R^2\tau e_3|
 \ge aR-R^{-1}\max_{\mathcal K}|X|\longrightarrow\infty .
\]
By Proposition~\ref{prop:endmodels}, every sequence has a subsequence with the same limit, so
\[
 \N^{R^2}_\tau\longrightarrow
 \Sph^1(\sqrt{2\tau})\times\R e_3
 \quad\text{locally smoothly with multiplicity one}.
\]
Hershkovits' theorem~\cite{Her} applies to the properly embedded
surface $M$ and gives the bowl soliton.

If $\la_E=2$, Theorem~\ref{thm:width} places $M$ in a vertical slab.
The classification of collapsed translators of finite genus and
entropy two~\cite{GMM2} gives a possibly tilted grim reaper cylinder
or a $\Delta$-wing.

All four models are convex and diffeomorphic to $\R^2$~\cite{HIMW}.
Thus $g(M)<\infty$ and failure of mean convexity imply $\la(M)\ge3$.
The simply connected pitchfork~\cite{HMW} has entropy three and contains
a vertical line $\ell$~\cite{Chini,Semigraphical}. Hence
$H|_\ell=\langle\nu,e_3\rangle|_\ell=0$. Tracing the Weingarten
equation in a geodesic frame and using Codazzi's identity~\cite{Carmo} gives
\[
 \begin{aligned}
 \Delta\nu&=-\nabla H-|A|^2\nu,\\
 \Delta H&=\langle\Delta\nu,e_3\rangle
          =-\langle\nabla H,\nabla z\rangle-|A|^2H.
 \end{aligned}
\]
If $H\ge0$ for some normal, then $\sys H\le0$ and $H$ attains its
minimum on $\ell$. The strong minimum principle~\cite{GT} gives
$H\equiv0$, hence a vertical plane, contrary to entropy three.
\end{proof}

\startresult
\begin{corollary}[Stability below entropy three]\label{cor:stability}
If $\la(M)<3$ and $M$ is stable for $\int_M e^z\dd\mu$ under compactly
supported normal variations, then $M$ is convex and belongs to the
list in Theorem~\ref{thm:main}.
\end{corollary}
\begin{proof}
Stability gives $g(M)=0$ by Kunikawa and Saito~\cite{KS}.
Apply Theorem~\ref{thm:main}.
\end{proof}
This proves the case $\la(M)<3$ of Chini's stability
conjecture~\cite{Chini}.

\end{document}